\documentclass[leqno,oneside]{amsart}

\usepackage[
    left=2.7cm,
    right=2.7cm,
    bottom=3.3cm
    ]{geometry}
\usepackage{fancyhdr}
\usepackage{cite}
\usepackage{indentfirst}

\usepackage{graphicx}
\usepackage{epstopdf}
\usepackage[caption=false]{subfig}
\graphicspath{{./pics/}}
\usepackage{tikz} 
\usetikzlibrary{positioning, shapes.geometric}
\usetikzlibrary{arrows}

\usepackage{color}
\usepackage{xcolor}
\usepackage{hyperref}
\hypersetup{hidelinks} 
\usepackage{url}

\ifpdf
 \DeclareGraphicsExtensions{.eps,.pdf,.png,.jpg}
\else
 \DeclareGraphicsExtensions{.eps}
\fi

\usepackage{amsmath,amssymb,amsthm,amsfonts}
\usepackage{algorithm}
\usepackage{algorithmic}
\newtheorem{theorem}{Theorem}[section]
\newtheorem{lemma}[theorem]{Lemma}
\newtheorem{proposition}[theorem]{Proposition}
\newtheorem{remark}[theorem]{Remark}

\newtheorem{corollary}[theorem]{Corollary}
\newtheorem{assumption}[theorem]{Assumption}
\newtheorem{definition}[theorem]{Definition}

\numberwithin{theorem}{section}
\numberwithin{equation}{section}
\numberwithin{figure}{section}
\numberwithin{algorithm}{section}
\usepackage{mathrsfs}
\usepackage{bm}
\usepackage{enumerate}
\usepackage{threeparttable}
\usepackage{booktabs}
\usepackage{verbatim}

\usepackage[T1]{fontenc}
\usepackage{lmodern}
\usepackage{microtype}
\usepackage{enumitem}

\newcommand{\E}{\mathcal{E}}

\newcommand{\norm}[1]{\left\lVert#1\right\rVert}

\newcommand{\Rea}{\operatorname{Re}}
\newcommand{\Ima}{\operatorname{Im}}

\DeclareMathOperator{\supp}{supp}
\providecommand{\det}{\operatorname{det}}

\providecommand{\diag}{\operatorname{diag}}
\providecommand{\det}{\operatorname{det}} 

\newcommand{\diff}{{\mathrm d}}
\newcommand{\mi}{{\rm i}}

\newcommand{\ls}{\lesssim}
\newcommand{\gs}{\gtrsim}
\newcommand{\mcD}{\mathcal{D}}
\newcommand{\tmcD}{{\mathcal{D}^e}}
\newcommand{\mcL}{\mathcal{L}}

\definecolor{upmlblue}{RGB}{53,94,123}
\definecolor{upmlred}{RGB}{173,73,59}
\definecolor{upmlink}{RGB}{41,59,72}

\title[Stability and FEM for Helmholtz equation with UPML]{
    Wavenumber-explicit stability and high-order finite element analysis of Helmholtz scattering with uniaxial PML truncation
    }
\author{Yonglin Li}
\address[Y. Li]{School of Mathematics and Statistics, Wuhan University, Wuhan 430072, People's Republic of China}
\email{yonglin.li@whu.edu.cn}

\author{Yihan Wang}
\address[Y. Wang]{School of Mathematics and Statistics, Wuhan University, Wuhan 430072, People's Republic of China}
\email{yihan\_wang@whu.edu.cn}

\author{Juntao You} 
\address[J. You]{School of Artificial Intelligence, Hubei Center for Applied Mathematics, and Hubei Key Laboratory of Computational Science, Wuhan University, Wuhan 430072, People's Republic of China.}
\email{youjuntao@whu.edu.cn}

\thanks{The first and second author were supported in part by the National Key R\&D Program of China
(No. 2024YFA1012600), NSF of China (No. 12501562), and Hubei Provincial NSF (No. 2025AFB272).
The third author was supported in part by National Natural Science Foundation of China (No. 12401121), the Science and Technology Innovation Platform Program of Hubei Province (No. 2025CSA119), the Fundamental Research Funds for the Central Universities under Grants 2042026fg0009}



\begin{document}
\begin{abstract}
    This paper establishes an optimal-order wavenumber-explicit stability estimate for uniaxial perfectly matched layer (UPML) formulation of exterior Helmholtz scattering by an interior star-shaped sound-soft obstacle with $C^{1,1}$ boundary in dimensions $n=2,\,3$. The proof uses a new analytical approach based on a Rellich--Morawetz identity derived here for a normalized PML equation and requires only global $W^{1,\infty}$ regularity of the absorbing functions. The analysis also gives the first decomposition of the UPML solution into elliptic and analytic parts with unweighted estimates for both. Combining this decomposition with spectral truncation and a modified elliptic projection yields the first preasymptotic error bound for the $p$th-order FEM applied to the UPML problem. For a compactly supported source term in $H^{p-1}$, the error in the energy norm on the physical domain is bounded by $C_1 (kh)^p + C_2 k(kh)^{2p} + C_3 k^{n-3}e^{-2k\tau}$, provided that $k(kh)^{2p}$ is sufficiently small, where $k$ is the wavenumber, $h$ is the mesh size, and $\tau$ denotes the PML attenuation parameter. This bound shows that higher-order elements can reduce the pollution error without local mesh refinement near corners. Numerical experiments are presented to demonstrate the theoretical results.
\end{abstract}
\maketitle

\section{Introduction}

In this paper, we consider the scattering of time-harmonic acoustic waves with time dependence $e^{-\mi\omega t}$ by a sound-soft obstacle, as described by the Helmholtz problem in an unbounded domain:
\begin{subequations}\label{eq:model}
    \begin{alignat}{2}
        -\Delta u - k^2 u &= f &\quad&\text{in }\mathbb{R}^n\setminus\overline\Omega_0, \\
        u&=0 & &\text{on }\Gamma_0:=\partial\Omega_0, \\
        \left|\frac{\partial u}{\partial r} - \mi ku\right| &= o\big(r^{\frac{1-n}{2}}\big) & & \text{as }r:=|x|\to\infty,
    \end{alignat}
\end{subequations}
where $u$ denotes the scattered field, $k \geq 1$ is the wavenumber, and $f\in L^2(\mathbb{R}^n)$ is a compactly supported source term.
Here $\Omega_0=\emptyset$ or $\Omega_0 \subset \mathbb{R}^n$ denotes a bounded obstacle with a $C^{1,1}$ boundary $\Gamma_0$. If $\Omega_0 \neq \emptyset$, we further assume that $\Omega_0$ is star-shaped with respect to $x^\circ \in \mathbb{R}^n$, namely,
\begin{equation}\label{eq:star-shaped}
    (x-x^\circ)\cdot\nu_{\Omega_0}(x)\ge0\quad \text{for }x\in\Gamma_0,
\end{equation}
where $\nu_{\Omega_0}$ denotes the outward unit normal of $\Omega_0$. When $\Omega_0=\emptyset$, we set $x^\circ = 0$.

Since \eqref{eq:model} is posed in an unbounded domain, the radiation condition has to be treated before a finite element discretization can be applied. Common truncation methods include {absorbing boundary conditions \cite{em77,bt80,bgt82}}, Dirichlet-to-Neumann (DtN) boundary condition \cite{cm08,ms10}, and perfectly matched layer (PML) method {\cite{berenger94}}. The PML method is based on a complex stretching of the coordinates {\cite{cjm97}}, under which outgoing waves decay exponentially in the PML layer. Both radial PMLs {\cite{ls98,cl05,lw19,cgn+22,gls23}} and uniaxial PMLs (UPMLs) {\cite{ty98,CW08,cx13,wz26,ags26}} have been widely used. Compared with radial PMLs, UPMLs are more convenient for Cartesian discretizations: they allow for structured meshes, often require fewer degrees of freedom, and are naturally compatible with source-transfer domain decomposition methods\cite{cx13, DuWu2020}.

An important issue for PML problems with large wavenumber is the wavenumber-explicit stability of the truncated PML problem. In the $H^1$-norm, the optimal stability constant is typically of order $O(1)$, corresponding to an inf-sup constant of order $O(k^{-1})$. 
The existing analyses of PML stability mainly follow two approaches. The first uses explicit representations of the solution together with asymptotic estimates for Bessel or Hankel functions. For piecewise constant absorbing functions, this approach was used to prove optimal-order stability estimates for radial PML in \cite{lw19} and for UPML in \cite{wz26}. The second approach is based on semiclassical analysis. Within this framework, \cite{gls23} established an optimal-order stability estimate for radial PML with a $C^3$ absorbing function, while \cite{ags26} proved the corresponding result for UPML under a stronger assumption that the absorbing function is $C^\infty$ and is constant near the outer boundary of the PML layer. {We remark that,}
for Helmholtz problems with impedance or DtN boundary conditions, optimal wavenumber-explicit stability estimates can often be obtained from Rellich or Rellich--Morawetz identity. The main idea is to test the equation with a multiplier involving
\[
    (x-x^\circ)\cdot\nabla u
\]
and integrate by parts. Under the star-shaped condition \eqref{eq:star-shaped}, the resulting boundary terms have a favorable sign, which leads to the desired stability estimate; see, e.g., \cite{ml68,cf06,hetmaniuk07,sw07,cm08,gps19}. 
In particular, Graham et al.~\cite{gps19} used a Morawetz-type identity to prove stability for Helmholtz problem with real, symmetric, spatially varying coefficients and an impedance boundary condition on the outer boundary.
The proof is direct and requires only mild assumptions on the geometry.
However, it is much more difficult to extend this argument to PML problems. After a complex stretching, the PML differential operator takes the form
\begin{align}
    \mathcal{L}_k^{\rm PML}:=-\nabla\cdot(A\nabla)-k^2B, \label{eq:PML-op}
\end{align}
where $A$ and $B$ are complex-valued and spatially varying PML coefficients. The standard Rellich argument does not apply directly to the PML equation because the usual multiplier produces additional terms of indefinite sign involving the PML coefficients and their derivatives. Chaumont-Frelet et al. \cite{cgn+22}
made an important step in this direction by using a Rellich-type argument to derive a wavenumber-explicit stability estimate for a two-dimensional radial PML problem. Their analysis assumes that the PML parameter is of the form $\gamma k^{-1}$, where $\gamma$ is bounded independently of $k$. Thus, the PML operator $\mathcal{L}_k^{\rm PML}$ can be treated as a small perturbation of the original Helmholtz operator $\mathcal{L}_k :=-\Delta - k^2$ as $k$ increases. 
This assumption, however, does not cover the usual situation in which the PML parameter is independent of $k$, or is chosen large to obtain stronger decay in the PML layer.

One of the main contributions in this paper is a stability estimate with optimal wavenumber dependence for the UPML problem in two and three dimensions. To establish this estimate, we derive a new complete Rellich--Morawetz identity for the UPML problem by replacing $x-x^\circ$ in the standard multiplier with a specially designed vector field $X$ that controls the gradient terms where absorption begins. The major difficulty is to handle all the additional terms generated by the complex PML coefficients. Instead of treating the PML operator as a small perturbation, we  retain these terms and estimate them directly using the energy method. The analysis for stability 
requires only global $W^{1,\infty}$-regularity of the absorbing functions. {For sufficiently large $k$, we obtain a wavenumber-uniform stability bound, which extends to all $k\ge 1$ under Assumption \ref{as:Csol}.}
{Our proof shows for the first time that, in stability analysis, PML truncation can be treated in much the same way as an impedance or DtN boundary condition. Moreover, the approach developed here for UPML extends readily to radial PMLs and to other wave equations, including Maxwell's equations. We believe that this approach offers a compelling alternative to existing methods and represents a decisive advance that will reshape the stability analysis of PML problems at large wavenumbers.}

Another main contribution of this paper is the preasymptotic error estimate for high-order finite element method (FEM) applied to UPML problem. It is well-known that the numerical approximation of Helmholtz equation \eqref{eq:model} becomes difficult when $k$ is large. 
The standard FEM suffers from the so-called pollution effect \cite{ib95,bs00}. 
For $p$-th order FEM, a typical preasymptotic error estimate
is
\begin{align}
    \|u-u_h\|_{1,k} \lesssim (k^ph^p+k^{2p+1}h^{2p})\|f\|_{L^2}, \label{est:error}
\end{align}
provided that $k(kh)^{2p}$ is sufficiently small {and $f \in H^{p-1}$}; see, e.g., \cite{dw15,gs25,lw25}. The first term is the approximation error and the second one is the pollution error.  
Thus, keeping $kh$ small is in general not sufficient to control the finite element error uniformly as $k$ increases, while increasing $p$ can reduce the pollution error. 
Various methods have been developed to reduce the pollution error, such as the $hp$-FEM \cite{ms10,ms11}, the CIP-FEM \cite{dw15,zw23,lly24}, {the multiscale methods \cite{gp15,peterseim16}, the plane-wave discontinuous Galerkin (PWDG) method \cite{ghp09,hmp16}, and other DG methods \cite{fw09,mps13,clx13,cz14}.}

The decomposition of solution into an elliptic part and an analytic part, {introduced by Melenk and Sauter \cite{ms10} for Helmholtz equation}, plays an important role in deriving the preasymptotic error estimates \eqref{est:error} for high-order FEM. 
For domains with analytic boundaries, such estimates have been obtained for Helmholtz equation with DtN boundary \cite{ms10}, impedance boundary \cite{zw13,dw15}, and radial PML truncation \cite{lw25}. 
For domains with boundaries of finite smoothness, the analysis in \cite{gs25} covers several boundary conditions and requires both the obstacle boundary and the outer truncation boundary to be of class \(C^{p,1}\). 
However, for a general convex polygonal domains, corner singularities can limit the global regularity of the solution even when the data are smooth. Melenk and Sauter~\cite{ms11} developed a regularity decomposition with corner-weighted estimates for Helmholtz problem with impedance boundary condition, {under the resolution conditions that $kh/p\leq c_1$ and $p\geq c_2 \ln k$, and the mesh has at least $c_3p$ geometric layers at each vertex.} Esterhazy and Melenk~\cite{EsterhazyMelenk2012} further extended this analysis to general polygons.
In this paper, we combine the derived stability estimate with {the global extension of solution and Fourier cutoff technique in \cite{ms10}} to decompose the UPML solution into elliptic and analytic parts with unweighted Sobolev estimates. This decomposition requires only \(C^{1,1}\)-regularity of the obstacle boundary.
{Combining the decomposition with super-approximation estimate \cite{brenner20,lqxy24}, spectral truncation \cite{gs25,lw25}, and a modified elliptic projection technique \cite{zw13,dw15},} we further derive the preasymptotic error estimates with an error bound of $h+(kh)^p+k(kh)^{2p}$, under the condition that $k(kh)^{2p}$ is sufficiently small. 
This shows that increasing the order $p$ can reduce the pollution error without local mesh refinement near corners.

The remainder of this paper is organized as follows. In Section \ref{sec:pml-main}, we introduce the UPML formulation and present the main results for PML solution. In Section \ref{sec:proof-main}, we derive a new Rellich--Morawetz identity, {prove a wavenumber-explicit stability estimate for the UPML solution, and establish a regularity decomposition of solution with unweighted estimates.} Section \ref{sec:fem} is devoted to the preasymptotic error estimate for $p$-th order FEM. Numerical experiments are reported in Section \ref{sec:num} to validate the theoretical results.

\section{PML method and main results}\label{sec:pml-main}
\subsection{Notation}
For any domain $G\subset\mathbb{R}^n$, the standard Sobolev spaces, such as $W^{m,p}(G)$, $H^m(G)$, and $L^2(G)$, together with notation for the corresponding norms and inner products, are adopted; see, e.g., \cite{af03}. 

Let $C$ denote a generic positive constant that may vary with different occurrences but is independent of the wavenumber $k$ and the mesh size $h$. We also use the shorthand notation $A\ls B$ and $A\gs B$ for the inequalities $A\leq CB$ and $A\geq CB$. $A\eqsim B$ means that $A\ls B$ and $A\gs B$ hold simultaneously.
For brevity, we denote by $\partial_j:=\partial_{x_j}$ the partial derivative with respect to $x_j$, and by $D^2$ the Hessian operator.
We also write the summation simply as 
\begin{align*}
    \sum_j:=\sum_{j=1}^n, \quad \sum_{j,l}=\sum_{j=1}^n\sum_{l=1}^n.
\end{align*}

\subsection{The truncated PML problem}
\begin{figure}[thbp]
    \centering
    \begin{tikzpicture}[scale=0.5]
        \def\Lx{5.2}
        \def\Ly{3.8}
        \def\lx{3.8}
        \def\ly{2.6}
        \fill[gray!15] (-\Lx,-\Ly) rectangle (\Lx,\Ly);
        \fill[white] (-\lx,-\ly) rectangle (\lx,\ly);
        \draw[thick] (-\Lx,-\Ly) rectangle (\Lx,\Ly);
        \draw[thick,dashed] (-\lx,-\ly) rectangle (\lx,\ly);
        \fill[gray!55]
        plot[smooth cycle, tension=0.8] coordinates {
            (-1.25, 0.10)
            (-1.00, 0.85)
            (-0.30, 1.15)
            ( 0.55, 0.95)
            ( 1.15, 0.35)
            ( 1.05,-0.35)
            ( 0.45,-0.90)
            (-0.30,-0.75)
            (-0.85,-0.45)
        };
        \draw[thick]
        plot[smooth cycle, tension=0.8] coordinates {
            (-1.25, 0.10)
            (-1.00, 0.85)
            (-0.30, 1.15)
            ( 0.55, 0.95)
            ( 1.15, 0.35)
            ( 1.05,-0.35)
            ( 0.45,-0.90)
            (-0.30,-0.75)
            (-0.85,-0.45)
        };
        \node at (0,0.15) {$\Omega_0$};
        \node at (1.25,1.75) {\small physical domain};
        \node at (-1.35,3.25) {\small PML layer};
        \draw[->] (-1.6,-1.2) -- (-0.95,-0.55);
        \node[left] at (-1.6,-1.2) {$\Gamma_0$};
        \draw[<->] (\lx+0.1,-1.15) -- (\Lx-0.1,-1.15);
        \node[below] at ({(\lx+\Lx)/2},-1.15) {$d_1$};
        \draw[<->] (3.1,\ly+0.1) -- (3.1,\Ly-0.1);
        \node[right] at (3.1,{(\ly+\Ly)/2}) {$d_2$};
    \end{tikzpicture}
    \caption{Geometry of the UPML with a smooth obstacle.}
    \label{fig:upml_geometry}
\end{figure}
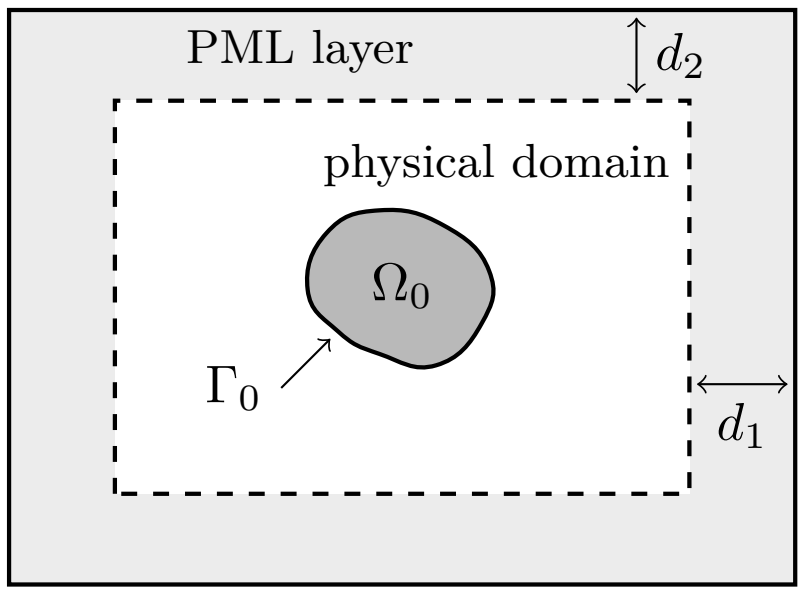

The PML problem can be viewed as a complex coordinate stretching of the original scattering problem \eqref{eq:model}. 
Fix $l_j, d_j>0$ and denote $L_j = l_j + d_j$, where $d_j$ denotes the width of the PML in the $j$-th direction. {Denote $B_m = \prod_{j=1}^{n}(-m_j,m_j)$.}
We assume that $\Omega_0 \Subset B_l$ and $\supp f\subset \Omega_1:=B_l\setminus\overline\Omega_0$, where $\Omega_1$ is called the physical domain. We also denote by $\Omega:=B_L\setminus\overline \Omega_0$ the entire computational domain; see Figure \ref{fig:upml_geometry}.

We define $\alpha_j(t):=1+\mi\sigma_j(t)$, where $\sigma_j\in W^{1,\infty}(\mathbb{R})$ satisfies 
\begin{align}
    {
    \begin{cases}
        \sigma_j(-t)=\sigma_j(t)\;\; \text{for } t\in\mathbb{R},\;\;
        \sigma'_j(t)\geq 0 \;\;\text{for } t\geq 0, \\
        \sigma_j(t)=0 \;\; \text{for } |t|\leq l_j,\quad
        \sigma_j(t) \geq \gamma_0 > 0 \;\; \text{for } |t|> l_j + \epsilon,
    \end{cases}\label{eq:sigma}
    }
\end{align}
{for any $\epsilon>0$, with $\gamma_0$ depending on $\epsilon$}.
Then the complex coordinate stretching is given by
\begin{align*}
    \tilde x_j := \int_0^{x_j} \alpha_j(t) \diff t \quad \text{and}\quad \tilde x = (\tilde x_1, \cdots, \tilde x_n).
\end{align*}
The stretched PML solution $\tilde u(x) := u(\tilde x)$ satisfies
\begin{align*}
    -\Delta_{\tilde x} \tilde u - k^2 \tilde u = 0 \quad \text{in }\mathbb{R}^n\setminus\overline B_l.
\end{align*}
which, by the chain rule, gives the following PML equation
\begin{align*}
    -\nabla\cdot(A\nabla \tilde u) - B k^2\tilde u = 0 \quad \text{in }\mathbb{R}^n\setminus\overline B_l,
\end{align*}
where $B$ and $A$ are given by
\begin{align*}
    B=\prod_{j=1}^{n}\alpha_j,\quad
    A=\diag\left(\frac{B}{\alpha_1^2},\cdots,
                          \frac{B}{\alpha_n^2}\right).
\end{align*}
The PML solution $\tilde u$ is expected to decay exponentially
(see, e.g., \cite{cx13,ags26,wz26}). Hence, the PML solution is truncated at the boundary $\partial B_L$, where $\tilde u$ is sufficiently small. Then we arrive at the truncated PML problem in a bounded domain $\Omega$:
\begin{align}
    -\nabla \cdot (A\nabla \hat u) - Bk^2\hat u = f \quad \text{in } \Omega; \qquad
    \hat u = 0 \quad \text{on } \partial \Omega, \label{eq:PML}
\end{align}
Since $\tilde x_j = \tilde x_j(x_j)$ depends only on $j$-th direction, such a PML method is called the uniaxial PML (UPML) method \cite{CW08,cx13}.

For simplicity, we denote the inner products and $H^m$-norm by
\begin{align*}
    (\cdot,\cdot):=(\cdot,\cdot)_\Omega,  \quad \langle\cdot,\cdot\rangle:=\langle\cdot,\cdot\rangle_{\partial\Omega}; \qquad 
    \|\cdot\|_{m} := \|\cdot\|_{H^m(\Omega)}, \quad \|\cdot\|_{0} := \|\cdot\|_{L^2(\Omega)}.
\end{align*}
For any $G \subset \mathbb{R}^n$, the energy norms are defined by
\begin{equation*}
    {\|v\|_{1,k,G} := \big(\|\nabla v\|^2_{L^2(G)} + k^2\|v\|^2_{L^2(G)}\big)^{1/2}, \qquad \|v\|_{1,k}:= \|v\|_{1,k,\Omega}.}
\end{equation*}
Define the sesquilinear form by $a(u,v):=(A\nabla u,\nabla v) -k^2(Bu,v)$, 
the weak formulation of (\ref{eq:PML}) reads as: 
\begin{equation}\label{eq:original}
    \mbox{Find $\hat u\in H_0^1(\Omega)$, such that} \;\; a(\hat u,v) = (f,v)_{\Omega_1} \quad \forall v \in H^1_0(\Omega).
\end{equation}


\subsection{Stability estimate}
Now, we consider a general PML problem. Suppose $g\in {L^2(\Omega)}$ and 
let $z$ be the solution to the following PML equation:
\begin{align}
    - \nabla\cdot(A\nabla z) - B k^2 z = g \quad\text{in }\Omega; \qquad
    z=0 \quad \text{on }\partial\Omega. \label{eq:PML:z}
\end{align}    
Here, we allow the source term $g$ to be nonzero in the PML layer, since the duality argument for the $L^2$-error estimate of the FEM requires taking $g=\hat u-u_h$, where $u_h$ denotes the discrete solution.

{Throughout this paper, we make the following assumption.}

\begin{assumption}\label{as:Csol}
    For $g \in L^2(\Omega)$, the problem \eqref{eq:PML:z} has a unique solution $z\in H_0^1(\Omega)$. 
    Therefore, the solution to the UPML problem \eqref{eq:original} is also well-defined.
\end{assumption}

\begin{remark}
    Well-posedness of the UPML problem has been established in several settings. For absorbing functions that are constant beyond a fixed transition region, \cite{bp13,cx13} proved well-posedness when the product of the PML strength and layer thickness is sufficiently large.       For the two-dimensional problem without an obstacle, the inf-sup condition of \cite{cx13} yields $\|z\|_{1,k}\lesssim  k^{1/2}\|g\|_0$ for $L^2$-source data. For two-dimensional two-layer media without obstacles, \cite{llw24} established well-posedness for general absorbing functions, including polynomial functions, under positive total absorption in each direction. For piecewise constant absorbing functions and smooth star-shaped sound-soft obstacles in two dimensions, \cite{wz26} proved the well-posedness and obtained $\|z\|_{1,k}\lesssim \|g\|_0$ under suitable PML conditions. Since this work focuses on wavenumber-explicit stability and high-order FEM error analysis, we assume well-posedness without a separate proof.
\end{remark}

The following two theorems establish an optimal-order stability estimate in wavenumber $k$ for the PML problem \eqref{eq:PML:z} and a decomposition with unweighted Sobolev estimates of the PML solution. These are two of the main results of this paper and play a key role in the preasymptotic error analysis of FEM.  Their proofs are deferred to the next section.

\begin{theorem}\label{thm:stab}
   For every $k\geq 1$, there exists a constant $C_{\rm stab}>0$, depending only on the geometry of $\Omega$, the PML absorbing functions $\sigma_j$, and the layer thicknesses $d_j$, but independent of $k$, such that the solution $z\in H^2(\Omega)\cap H_0^1(\Omega)$ to the PML problem \eqref{eq:PML:z} satisfies
    \begin{equation}\label{eq:stability}
        \norm{z}_{1,k}+k^{-1}\|D^2z\|_0\le C_{\rm stab} \norm g_0.
    \end{equation}
\end{theorem}

\begin{theorem}
\label{thm:decomp}
    
    There exists a decomposition $z = z_{\mathcal E} + z_{\mathcal A}$ of the solution to problem \eqref{eq:PML:z} such that
    \begin{alignat}{2}
        \|z_{\mathcal E}\|_{j} &\lesssim k^{j-2} \|g\|_0, &\quad &j=0,1,2;\label{eq:ze} \\
        \|z_{\mathcal{A}}\|_{j} &\lesssim k^{j-1} \|g\|_0, & &j \in \mathbb{N}_0.\label{eq:za}
    \end{alignat}
\end{theorem}

The stability result for the truncated PML solution follows directly from Theorem \ref{thm:stab}.
\begin{corollary}
     The truncated PML solution to the original PML problem \eqref{eq:PML} satisfies
    \begin{align}
        k\|\hat u\|_0 + \|\hat u\|_1 + k^{-1}\|\hat u\|_2 \lesssim \|f\|_{L^2({\Omega}_1)}.
    \end{align}
\end{corollary}

The following inf-sup condition can be established by following the arguments in \cite{cm08,lw19} and using Theorem \ref{thm:stab}. {The proof is deferred to the next section.}
\begin{corollary}[Inf-sup condition]\label{thm:inf-sup}
    The following inf-sup condition of PML problem holds:
    \begin{align}
        \inf_{0 \neq w \in H_0^1(\Omega)}\sup_{0 \neq v \in H_0^1(\Omega)} \frac{|a(w,v)|}{\|w\|_{1,k}\|v\|_{1,k}} \eqsim \frac{1}{k}. \label{eq:inf-sup}
    \end{align}
\end{corollary}

\subsection{Convergence analysis}
In this subsection, we recall that $f\in L^2(\Omega_1)$ and establish the convergence of the PML problem \eqref{eq:original}. 
Denote the exterior layer domain by $\Omega_2 = B_L \setminus \overline{B}_{\tilde l}$ for any fixed $\tilde l_j$ such that $0 < l_j < \tilde l_j < L_j$, and let
\begin{align}
    \label{eq:convergence-order}
    \vartheta_k = k^{\frac{n-3}{2}} e^{-k\tau}, \quad\text{where}\;\;  
    \tau = \min_j \frac{(\tilde l_j - l_j) S_j}{\sqrt{M_j^2 + (\tilde l_j - l_j)^2}}, \;
    M_j^2 = \sum_{i\neq j}(L_i+l_i)^2, \; S_j = \int_{l_j}^{\tilde l_j}\sigma_j(t) \diff t. 
\end{align}

First, we have the following estimate for the stretched PML solution in the exterior layer. 
Since many of the arguments are similar to those in previous works, e.g., \cite{cx13,gls23,ags26}, we omit some technical details.
\begin{lemma}\label{lem:ext-convergence}
    For $f_0 \in L^2(\Omega_1)$ and $f_1 \in L^2(\Omega_1)^n$, let $z$ be the solution to Helmholtz equation \eqref{eq:model} with source ${\bf 1}_{\Omega_1}f_0 - \nabla \cdot ({\bf 1}_{\Omega_1}f_1)$ in the distributional sense. Then the PML solution $\tilde z(x):= z(\tilde x)$ satisfies
    \begin{align}
        a(\tilde z, v) = \int_{\Omega_1} (f_0\overline{v}+ f_1 \cdot \nabla\overline{v}) \diff x \;\;\forall v \in H_0^1(\Omega), \quad\text{and} \quad \|\tilde z\|_{1,k,\Omega_2} \ls \vartheta_k \|f_0,f_1\|_{0,k}, \label{est:tz-O2}
    \end{align}
    where $\|f_0,f_1\|_{0,k} := \big(\|f_0\|_{L^2(\Omega_1)}^2 + k^2 \|f_1\|_{L^2(\Omega_1)}^2\big)^{1/2}$.
\end{lemma}
\begin{proof}
    For a star-shaped obstacle $\Omega_0$, the DtN inf-sup estimate in \cite{cm08} on a fixed enclosing ball centered at a star center yields $\|z\|_{1,k,\Omega_1} \ls \|f_0,f_1\|_{0,k}$. Let $\zeta \in C^\infty(\mathbb{R}^n)$ be the cutoff function that vanishes near $\overline\Omega_0$ and equals one outside a compact subset of ${B}_l$, with $\supp \nabla \zeta \Subset \Omega_1$. Define $Z:=\zeta z$. Obviously, $Z = z$ in $\Omega_2$. A direct calculation gives that $Z$ is the solution to \eqref{eq:model} with source $F_0 - \nabla\cdot F_1$, where 
    \begin{align*}
        F_0 = \zeta f_0 + \nabla\zeta\cdot f_1 - 2\nabla\zeta \cdot \nabla z - (\Delta \zeta)z,\qquad F_1 = \zeta f_1.
    \end{align*}
    It follows that $\|F_0,F_1\|_{0,k} \ls \|f_0,f_1\|_{0,k}$. If $\Omega_0 = \emptyset$, we let $Z=z$ and $F_0=f_0,\ F_1=f_1$.

    Let $s(x):=\Ima \tilde x$ and $\rho = \big(\sum_j (\tilde x_j - y_j)^2\big)^{1/2}$. 
    For $x_j > \tilde l_j$, the complex-distance estimate yields 
    \begin{align}
        \Ima \rho &\geq \frac{(x-y)\cdot s(x)}{|x-y|} \geq \tau + \kappa [(x_j-\tilde l_j)+(l_j-y_j)], \qquad 
        \kappa = \frac{\min_j S_j M_j^2}{(\sum_i(L_i+l_i)^2)^{3/2}} > 0. \label{est:Imrho}
    \end{align}
    Denote 
    \begin{align*}
        G_k(x,y)=
        \begin{cases}
             \frac{\mi}{4}H_0^{(1)}(k\rho(x,y)), & n=2, \\
             e^{\mi k\rho}/(4\pi\rho), & n=3.
        \end{cases}
    \end{align*}
    Similar to the kernel estimates in \cite{cx13}, we have $|\partial_x^{\gamma} \partial_y^{\mu} G_k| \ls k^{(n-3)/2+|\gamma|+|\mu|}e^{-k \Ima \rho}$. Hence,
    \begin{align*}
        \|\partial_x^\gamma \partial_y^\mu G_k\|_{L^2(\Omega_2\times B_l)} \ls k^{(n-5)/2+|\gamma|+|\mu|} e^{-k\tau} \quad \text{for } |\gamma|,|\mu| \leq 1.
    \end{align*}
    Then by Cauchy-Schwarz inequality, the stretched PML solution $\tilde Z(x) = \int_{B_l} (G_k F_0 + \nabla_y G_k \cdot F_1) \diff y$ satisfies
    \begin{align*}
        \|\tilde z\|_{1,k,\Omega_2} = \|\tilde Z\|_{1,k,\Omega_2} \ls \vartheta_k \|f_0,f_1\|_{0,k}.
    \end{align*}
    This completes the proof.
\end{proof}

\begin{theorem}
    Let $u$ and $\hat u$ solve the original problem \eqref{eq:model} and PML problem \eqref{eq:original}, respectively. Then
    \begin{align}
        \|u-\hat u\|_{1,k,\Omega_1} \ls k^{n-3}e^{-2k\tau} \|f\|_{L^2(\Omega_1)}. \label{est:convergence}
    \end{align}
\end{theorem}
\begin{proof}
    By Lemma \ref{lem:ext-convergence}, the extension $\tilde u(x)=u(\tilde x)$ satisfies $\|\tilde u\|_{1,k,\Omega_2} \ls \vartheta_k \|f\|_{L^2(\Omega_1)}$. Let $\chi \in C_c^\infty(B_L)$ be the cutoff function such that $\chi = 1$ on $B_{\tilde l}$. Set $\xi = \hat u - \chi \tilde u \in H_0^1(\Omega)$. Then, for all $v \in H_0^1(\Omega)$,
    \begin{equation}
        \label{eq:axiv}
        \begin{aligned}
            a(\xi,v) &= (f,v)_{\Omega_1} - a(\chi \tilde u, v) = a(\tilde u,\chi v) - a(\chi\tilde u,v) =: -r(\tilde u,v), \;\;\text{where} \\ 
            r(q,v) &= \int_{\Omega_2} (q A\nabla \chi\cdot\nabla\overline{v} - \overline{v} A\nabla q \cdot \nabla \chi ) \diff x \quad\text{with}\;\;
            |r(q,v)| \ls k^{-1}\|q\|_{1,k,\Omega_2}\|v\|_{1,k,\Omega_2}.
        \end{aligned}
    \end{equation}
    By the inf-sup condition \eqref{eq:inf-sup}, we have $\|\xi\|_{1,k} \ls \|\tilde u\|_{1,k,\Omega_2}$. 
    Let $z$ be the scattering solution to \eqref{eq:model} with source $k^2 {\bf 1}_{\Omega_1} \overline{\xi} - \nabla\cdot ({\bf 1}_{\Omega_1}\nabla\overline{\xi})$ in the distributional sense. 
    By Lemma \ref{lem:ext-convergence}, it holds
    \begin{align}
        \|\tilde z\|_{1,k,\Omega_2} \ls \vartheta_k \|k^2\xi, \nabla\xi\|_{0,k} \ls \vartheta_k k\|\xi\|_{1,k,\Omega_1}. \label{est:tz}
    \end{align}
    Testing the equation of $\tilde z$ by $\chi\overline{\xi} \in H_0^1(\Omega)$, using $A^{\rm T}=A$ and \eqref{eq:axiv}, 
    we get
    \begin{align*}
        \|\xi\|_{1,k,\Omega_1}^2 &= a(\tilde z, \chi\overline{\xi}) = a(\chi\xi, \overline{\tilde z}) = a(\xi, \chi\overline{\tilde z}) + r(\xi, \overline{\tilde z}) 
        = -r(\tilde u, \chi\overline{\tilde z}) + r(\xi, \overline{\tilde z}) \\
        &\ls k^{-1} (\|\tilde u\|_{1,k,\Omega_2} + \|\xi\|_{1,k,\Omega_2}) \|\tilde z\|_{1,k,\Omega_2} 
        \ls \vartheta_k \|\tilde u\|_{1,k,\Omega_2}\|\xi\|_{1,k,\Omega_1},
    \end{align*}
    which gives $\|\xi\|_{1,k,\Omega_1} \ls \vartheta_k \|\tilde u\|_{1,k,\Omega_2} \ls \vartheta_k^2 \|f\|_{L^2(\Omega_1)}$. 
    This completes the proof.
\end{proof}

\section{Proofs of Theorems \ref{thm:stab} and \ref{thm:decomp} {and Corollary \ref{thm:inf-sup}}}\label{sec:proof-main}
\subsection{Normalization and extension of PML}

We normalize the equation \eqref{eq:PML:z} as follows:
    \begin{equation}
        -B^{-1}\nabla\cdot(A\nabla z)-k^2z = B^{-1}g
    \end{equation}
Denote 
\[
 a_j:=\alpha_j^{-2}=r_j-\mi b_j,\qquad
 r_j=\frac{1-\sigma_j^2}{(1+\sigma_j^2)^2},\qquad
 b_j=\frac{2\sigma_j}{(1+\sigma_j^2)^2}, \qquad \text{and}\;\;
 {a_{\mathcal P}=\diag(a_1,\cdots,a_n).}
\]
Clearly, {$a_j\in W^{1,\infty}(\Omega)$  
and $0\le b_j <1$.} Define $\mathcal{P}z :=-B^{-1}\nabla\cdot(A\nabla z)$, a direct calculation gives 
\begin{equation}\label{eq:normalized-T}
\mathcal{P}z
 =-\sum_j\partial_j(a_j\partial_jz)
   +\frac12\sum_ja_j'\partial_jz,
\end{equation}
Hence, the PML equation \eqref{eq:PML:z} is written as
\begin{equation}\label{eq:normalized}
    \mathcal{P}z-k^2z =B^{-1}g \;\;\text{in }\Omega, \qquad z=0 \;\;\text{on }\partial\Omega.
\end{equation}
Furthermore, moving the first-order derivative term in \eqref{eq:normalized} to the right-hand side, we obtain the following shifted equation:
{
\begin{equation}\label{eq:divergence}
    \begin{gathered}
     -\sum_j\partial_j(a_j\partial_jz)-k^2z= h := B^{-1}g-\frac12\sum_ja_j'\partial_jz\;\;\mbox{in $\Omega$,}
     \qquad z=0\;\;\mbox{on $\partial\Omega$.}
    \end{gathered}
\end{equation}
}
{
\begin{definition}
    The principal coefficient matrix $a$ is said to be \textit{uniformly rotated elliptic} if there exist constants $\theta\in(-\pi/2,\pi/2)$ and $c_*>0$
    such that
    \begin{equation}
        \Rea\big(e^{\mi\theta}(a(x)\xi)\cdot\overline{\xi}\big)
        \geq c_*|\xi|^2,\quad \text{for all }\xi \in \mathbb{C}^n.
    \end{equation} 
\end{definition}
{
Denote $
 {\sigma_0 := \max_j \|\sigma_{j}\|_{L^\infty(\mathbb{R})},} \ \theta:=\arctan \sigma_0 \in (0,\pi/2).$
} A direct calculation gives
\begin{equation}\label{eq:ellipticity}
    \Rea(e^{\mi\theta}a_j) 
    \ge \frac{1}{1+\sigma_j^2}\cos\theta\ge(1+\sigma_0^2)^{-3/2}>0.
\end{equation}
{Thus, the principal matrix $a_{\mathcal{P}} = B^{-1}A$ of $\mathcal{P}$ is uniformly rotated elliptic with rotation angle $\theta$ and ellipticity constant $ c_* := (1+\sigma_0^2)^{-3/2}$.  
For the rest of this paper, we define a multiplier 
\begin{align}
    \omega := e^{-i\theta}/\bar B. \label{def:multiplier}
\end{align}
Using {$\overline{\omega v} = e^{\mi \theta} B^{-1}\overline{v}$, $\nabla(\overline{\omega v}) = e^{\mi\theta}(B^{-1}\nabla\overline{v}+\overline{v}\nabla B^{-1})$, and $A^{\rm T}=A$, }we get 
\begin{equation}
    a(u,\omega v) = e^{i\theta} \big[(a_{\mathcal{P}}\nabla u,\nabla v)+(A\nabla (B^{-1})\cdot \nabla u, v)-k^2(u,v) \big].
\end{equation}
Let 
\begin{equation}
    {\Upsilon}  = 1+\frac{\|{A\nabla (B^{-1})}\|^2_{L^\infty(\Omega)}}{2 c_*}. \label{eq:para}
\end{equation}
Then Young's inequality yields the following G{\aa}rding inequality: for any $v \in H_0^1(\Omega)$, 
\begin{equation}\label{eq:weighted-garding}
    \begin{aligned}
        \Rea a(v,\omega v) 
        &\geq \Rea (e^{\mi\theta} a_{\mathcal{P}}\nabla v, \nabla v) - \|A\nabla(B^{-1})\|_{L^\infty(\Omega)}\|\nabla v\|_0 \|v\|_0 - k^2 \|v\|_0^2 \\
        &\geq \frac{ c_* }{2}\|\nabla v\|_0^2-\Upsilon k^2\|v\|_0^2.
    \end{aligned}
\end{equation}

Moreover,} the coefficients of $\mathcal{P}$ satisfy Assumption \ref{as:extension}. Then  Proposition \ref{thm:extension} yields the following full-space extension of the PML equation \eqref{eq:normalized}.
\begin{lemma}[Extension of PML equation] 
    \label{apn:lem:global}
    Let $z\in H_0^1(\Omega)$ be the solution to PML equation \eqref{eq:normalized}. Then there exist an extension $Z=Ez\in H^1(\mathbb R^n)$ of $z$ and an extended operator $\mathcal P^e$ such that
    \begin{equation}\label{apn:eq:extension}
        \begin{gathered}
            Z|_{\Omega} = z;  \qquad 
            \|Z\|_{H^j(\mathbb{R}^n)} \ls \|z\|_{j} \;\; \text{for }j=0,1; \qquad 
            ({\mathcal{P}}^e - k^2)Z = G^e \;\;\text{in }\mathbb{R}^n,
        \end{gathered}
    \end{equation}
    where $G^e = E(B^{-1}g) +{ R_{\mathcal{P}}} z$, with  
    \begin{align}
        \|{ R_{\mathcal{P}}z}\|_{L^2(\mathbb{R}^n)} \lesssim \|z\|_{1}, \quad \text{and hence,}\quad \|G^e\|_{L^2(\mathbb{R}^n)} \ls \|g\|_0 + \|z\|_1. \label{est:Ge}
    \end{align}
    The extended operator ${\mathcal{P}^e}$ is given by
    \begin{equation}\label{apn:eq:A}
        {\mathcal{P}}^e  = -a^e:D^2 + b^e \cdot \nabla,
    \end{equation}
    where $a^e \in W^{1,\infty}(\mathbb{R}^n)$ is uniformly rotated elliptic and $b^e \in L^\infty(\mathbb{R}^n)$. 
    Then, by {Proposition \ref{lem:H2-regularity}, 
    we have $Z \in H^2(\mathbb{R}^n)$ and hence $z \in H^2(\Omega)$, with 
    \begin{align}
        \|D^2z\|_0 \ls k\|z\|_{1,k} + \|g\|_0. \label{est:D2z}
    \end{align}}
\end{lemma}

\subsection{Stability estimates in the layer}
For any width $\rho \in (0,\min_j d_j)$, whose value will be specified in the next subsection, we define the interface strips and the corresponding integrals as follows:
\begin{equation}\label{eq:strip}
 N_j:=\{x\in\Omega:l_j<|x_j|<l_j+\rho\}, \qquad N:= \Bigl(\sum_j\int_{N_j}|\partial_j z|^2\Bigr)^{1/2}.
\end{equation}
For $s=|t|-l_j > 0$, a direct calculation and the conditions of $\sigma_j$ in \eqref{eq:sigma} yield
\begin{equation} \label{eq:da2-b}
    {M_{\rho}:=\max_j \operatorname*{ess \ sup}_{l_j+\rho \leq |t| \le L_j} \frac{|a'_j(t)|^2}{b_j(t)} = \max_j \operatorname*{ess \ sup}_{l_j+\rho \leq |t| \le L_j}\frac{2|\sigma'_j(t)|^2}{\sigma_j(t)(1+\sigma_j(t)^2)}, }
\end{equation}
which is finite for any fixed $\rho > 0$.

Next, we establish the following estimates for $h$ and for the first- and second-order derivatives of $z$ in the PML layer, which will appear in the Rellich--Morawetz identity in the next subsection.
\begin{lemma}\label{lem:bound} 
    Let $h$ be defined by \eqref{eq:divergence} and $z\in H^2(\Omega)\cap H_0^1(\Omega)$ be the solution to \eqref{eq:divergence}. Let $\varepsilon>0$ be arbitrarily small and suppose that $k\geq \varepsilon^{-2} M_{\rho}$, then 
    \begin{equation}\label{est:bound}
        \begin{aligned}
            \max \biggl\{\|h\|_0, &\, \bigg(\sum_j \int_\Omega |a'_j\partial_j z|^2 \diff x \bigg)^{1/2}, \, 
            k^{1/2} \varepsilon  \bigg(\sum_j\int_{\Omega} b_j|\partial_jz|^2 \diff x\bigg)^{1/2},\, \\
            &\,k^{-1/2} \varepsilon\bigg(\sum_{j,\ell}\int_{\Omega} b_j|\partial_{j\ell}z|^2 \diff x\bigg)^{1/2}\biggr\} \leq c_{\rm aux} (\|g\|_0 + N + \varepsilon^2\|z\|_{1,k}), 
        \end{aligned}
    \end{equation}
    where $N$ is defined in \eqref{eq:strip} and $c_{\rm aux}$ is a constant independent of $k$, $\rho$, and $\varepsilon$.
\end{lemma}
\begin{proof}
    First, testing \eqref{eq:divergence} by $z$ and taking the imaginary part give
    \begin{equation}\label{eq:D_1}
        \sum_j\int_{\Omega} b_j|\partial_jz|^2 \diff x= -\Ima(h,z) \leq k^{-1}\|h\|_0\|z\|_{1,k},
    \end{equation}
    where we have used that $z = 0$ on $\partial\Omega$ and {$\Ima a_j = - b_j$}. Using \eqref{eq:da2-b} where $|x_j|-l_j\geq \rho$, we get
    \begin{equation}\label{est:dadz}
        \begin{aligned}
            \int_\Omega|a'_j\partial_j z|^2 \diff x &\leq  \int_{|x_j|-l_j < \rho} |a_j'\partial_jz|^2 \diff x + \int_{|x_j|-l_j\geq \rho}\frac{|a'_j|^2}{b_j} b_j|\partial_jz|^2 \diff x \\
            &\leq \|a'_j\|_\infty^2 N^2 +  {M_{\rho}} \int_\Omega b_j|\partial_j z|^2 \diff x.
        \end{aligned}
    \end{equation}
    Then, using the definition of $h$ and \eqref{eq:D_1}--\eqref{est:dadz}, we obtain
    \begin{align*}
        \|h\|_0^2 \ls \|g\|_0^2  + \sum_j \|a'_j\partial_j z\|_0^2 \ls \|g\|_0^2 + N^2 + M_{\rho} k^{-1} \|h\|_0 \|z\|_{1,k},
    \end{align*}
    which, by Young's inequality and the condition ${M_{\rho}}/{k}\leq \varepsilon^2$, gives the first estimate in \eqref{est:bound}: 
    \begin{align}
        \|h\|_0 \ls \|g\|_0 + N + \varepsilon^2 \|z\|_{1,k}. \label{est:h} 
    \end{align}
    Moreover, from \eqref{eq:D_1} and \eqref{est:h}, we get 
    \begin{align*}
        \sum_j\int_{\Omega} b_j|\partial_jz|^2 \diff x \ls k^{-1}\|z\|_{1,k} (\|g\|_0 + N + \varepsilon^2\|z\|_{1,k}) \ls k^{-1}(\varepsilon^2\|z\|_{1,k}^2 + \varepsilon^{-2}\|g\|_0^2 + \varepsilon^{-2} N^2),
    \end{align*}
    which is the third estimate in \eqref{est:bound}.
    Then the second estimate in \eqref{est:bound} follows from \eqref{est:dadz}. 
    
    It remains to prove the last estimate in \eqref{est:bound}. We rewrite the equation \eqref{eq:divergence} as follows:
    \[
     h=-\Delta z-\sum_j\partial_j\bigl((a_j-1)\partial_jz\bigr)-k^2z.
    \]
    Testing this equation by $-\Delta z$ gives
    \begin{equation}\label{eq:h-ddz}
        \begin{aligned}
            (h,-\Delta z)
            &=\norm{\Delta z}_{0}^2-k^2\norm{\nabla z}_{0}^2
            +\sum_{j,\ell\neq j}\int_{\Omega}\partial_j\bigl((a_j-1)\partial_jz\bigr) \partial_{\ell\ell}\bar{z}\diff x\\
            &\qquad+\sum_j\int_{\Omega} a_j'\partial_jz\,\partial_{jj}\bar{z} \diff x+\sum_j\int_{\Omega}(a_j-1)|\partial_{jj}z|^2 \diff x.
        \end{aligned}
    \end{equation}
    For $\ell\ne j$, integrating by parts twice gives
    \begin{equation}\label{eq:mixed}
     \int_{\Omega}\partial_j\bigl((a_j-1)\partial_jz\bigr)
                 \partial_{\ell\ell}\bar{z} \diff x
     =\int_{\Omega}(a_j-1)|\partial_{j\ell}z|^2 \diff x,
    \end{equation}
    where we have used that $\partial_{\ell\ell}z$ is tangential on an $x_j$-face and $\partial_jz$ is tangential on an $x_\ell$-face. 
    
    Taking the imaginary part of \eqref{eq:h-ddz} and using \eqref{eq:mixed} yield
    \begin{equation}
        \sum_{j,\ell}\int_{\Omega} b_j|\partial_{j\ell}z|^2 \diff x= -\Ima (h,-\Delta z) +\Ima\sum_j\int_{\Omega} a_j'\partial_jz\,\partial_{jj}\bar{z} \diff x
    \end{equation}
    By Cauchy-Schwarz inequality, \eqref{est:D2z}, and the first and second estimates in \eqref{est:bound}, we obtain
    \begin{align*}
        \sum_{j,\ell}\int_{\Omega} b_j|\partial_{j\ell}z|^2 \diff x&\ls \|h\|_0\|\Delta z\|_0 + \Big(\sum_j\|a_j'\partial_jz\|_0^2 \Big)^{1/2} \|D^2z\|_0  \\
        &\ls (\|g\|_0 + N + \varepsilon^2 \|z\|_{1,k})(k\|z\|_{1,k}+\|g\|_0)\\
        & \ls k(\varepsilon^{-2}\|g\|_0^2 + \varepsilon^{-2}N^2 + \varepsilon^2\|z\|_{1,k}^2).
    \end{align*}
    This completes the proof.
\end{proof}

\begin{remark}
    {Since $a_j-1=0$ in $B_l$, cutting off $z$ near $\overline{\Omega}_0$ and extending by zero into $\Omega_0$ yields a function $w\in H^2(B_L)\cap H_0^1(B_L)$ without changing either side of \eqref{eq:mixed}. The identity follows by integration by parts for smooth functions vanishing on $\partial B_L$ and extends to $w$ by density and continuity with respect to the $H^2$-norm.}
\end{remark}

\begin{remark}
    Since $a'_j=b_j=0$ in the physical domain $\Omega_1$, the estimates in \eqref{est:bound} characterize the stability of PML solution in the PML layer, where the weighted $H^1$ and $H^2$-estimates improve the dependence on $k$ by half an order compared with those over the entire domain $\Omega$. This improvement helps establish an optimal-order stability estimate in $k$ using the Rellich identity in the next section. 
\end{remark}

\subsection{Rellich--Morawetz identity}
Next, we derive a PML-type Rellich--Morawetz identity that will be used in the stability estimates for \eqref{eq:PML:z}. First, we construct a smooth auxiliary function.
\begin{lemma}\label{lem:multiplierX}
    For fixed $P > 0$, there is a smooth real-valued function $X=(X_1(x_1),\cdots,X_n(x_n))$ such that
    \begin{equation}\label{eq:multiplier-properties}
        X=x-x^\circ \text{ near }\Gamma_0,\qquad
        X\cdot\nu=0\text{ on }\partial B_L,\qquad \norm X_\infty\le R:=\Bigl(\sum_j(L_j+l_j+1)^2\Bigr)^{1/2}.
    \end{equation}
    Moreover, there is a constant $c_0\ge 0$ such that 
    \begin{equation}\label{eq:gain}
        p_j:=(2X_j'-1)r_j-X_jr_j' \ge\frac12+P {\bf1}_{N_j}-c_0b_j.
    \end{equation}
    where ${\bf 1}_{N_j}$ denotes the characteristic function on $N_j$,
\end{lemma}
\begin{proof}
Choose $\rho>0$ such that, for every $j=1,2,\cdots,n$,
\[
 4P\rho\le1,\qquad 2\rho<\min\{l_j,d_j/2\},\qquad
 \sigma_j(l_j+2\rho)\le 1/4,
\]
and, $\overline \Omega_0\subset\prod_j(-l_j+2\rho,l_j-2\rho)$.
Noting $\Omega_0\Subset B_l$, $\sigma'(t) \geq 0$ for $t \geq 0$, 
and $\sigma_j$ is continuous with $\sigma_j(l_j) = 0$, all the above conditions can be satisfied by choosing $\rho>0$ sufficiently small.
Let the cutoff functions $\psi_j,\chi_j \in C^{\infty}_c((-L_j,L_j))$ {be nonnegative and} satisfy
\[
\begin{aligned}
 \psi_j(t)&=1 &&\text{if }\bigl||t|-l_j\bigr|\le\rho,
 &\quad \psi_j(t)&=0 &&\text{if }\bigl||t|-l_j\bigr|\ge2\rho,\\
 \chi_j(t)&=1 &&\text{if }|t|\le l_j+d_j/2,
 &\quad \chi_j(t)&=0 &&\text{if }|t|\ge l_j+3d_j/4.
\end{aligned}
\]
Then we define
\[
 X_j(t):=\chi_j(t)\left(t-x_j^\circ+P\int_0^t\psi_j(s) {\diff s}\right).
\]
On the one hand, near $\partial\Omega_0$, we have $\psi_j=0$ and $\chi_j=1$, so that $X=x-x^\circ$. On the other hand, on $\partial B_L$, we have $\chi_j=0$, and hence $X\cdot\nu=0$. 
Moreover, we get
\begin{align*}
    |X_j(t)| &\leq |t| + |x_j^\circ| + P\bigg|\int_0^t \psi_j(s)\diff s\bigg| 
    \leq L_j + l_j + 4P\rho 
    \leq R,
\end{align*}
which gives \eqref{eq:multiplier-properties}.

It remains to prove \eqref{eq:gain}. If $|t|\le l_j$, then $r_j=1$,
$r_j'=0$, and $X_j'=1+P\psi_j\ge1$, so that $p_j\ge 1$.
If $l_j<|t|<l_j+\rho$, noting $0\le\sigma_j\le1/4$, we have $X_j'=1+P$ and $r_j\ge 1/2$, and hence $(2X_j'-1)r_j\geq P+\frac12$.
Moreover, 
{$X_j\sigma'_j \geq 0$, while $r_j' = \sigma'_j\frac{\mathrm d}{\mathrm d\sigma}\frac{1-\sigma^2}{(1+\sigma^2)^2}\big|_{\sigma=\sigma_j}$} with
\begin{align*}
    \frac{\mathrm d}{\mathrm d\sigma}\frac{1-\sigma^2}{(1+\sigma^2)^2}
    &=-\frac{2\sigma(3-\sigma^2)}{(1+\sigma^2)^3}\le 0 \quad {\text{for } \sigma=\sigma_j \in (0,1/4)}.
\end{align*}
It follows that $-X_jr_j'\ge0$ on this strip, and then $p_j\ge P+\frac12$.
If $|t| \geq  l_j + \rho$, it holds that
\begin{equation*}
    b_j(t) = \frac{2\sigma_j}{(1+\sigma_j^2)^2} \geq \frac{2\sigma_{j}(l_j+\rho)}{(1+\sigma_{0}^2)^2} > 0.
\end{equation*}
Let $
 c_0=\max_j\operatorname*{ess\,sup}_{l_j+\rho\le|t|\le L_j}
                   \frac{(1/2-p_j(t))_+}{b_j(t)}
$. By definition, $p_j \in L^\infty(\mathbb{R})$ and hence
$c_0$ is finite. Then,
\begin{equation*}
    p_j \geq 1/2-c_0b_j \quad \text{for }|t| \in  [l_j + \rho,L_j].
\end{equation*}
This completes the proof.
\end{proof}

\begin{remark}
    The width $\rho$ of the strips $N_j$ depends on the given constant $P$ but is independent of the wavenumber $k$. If $P$ is large, $\rho$ may need to be chosen small, and consequently $X_j'$ may be large, while the upper bound of $X_j$ remains unchanged. 

    The lower bound for $p_j$ in \eqref{eq:gain} shows that $p_j$ is uniformly positive in the physical domain $B_l\setminus\overline{\Omega}_0$, sufficiently large in the strips of the PML layer adjacent to the physical domain, and bounded from below, possibly by a negative constant, in the region farther away from the physical domain. In this latter region, the imaginary part of the PML equation provides additional damping, leading to a stronger stability estimate. 
\end{remark}

Next, denote
\begin{equation}\label{eq:q-M}
 q:=\frac{\nabla\cdot X-1}{2},\qquad Mz:=X\cdot\nabla z+qz,
\end{equation}
then we have the following PML-type Rellich--Morawetz identity, which will be used to derive the stability estimate for the PML problem \eqref{eq:PML:z}.

\begin{lemma}[Rellich--Morawetz identity]\label{lem:Rellich}
    Let $X$ be constructed in Lemma~\ref{lem:multiplierX}, and let
    $q,M$ be defined by \eqref{eq:q-M}.
    If $z\in H^2(\Omega)\cap H_0^1(\Omega)$ solves \eqref{eq:divergence}, then
    \begin{equation}\label{eq:rellich}
        \begin{aligned}
            2\Rea(h,Mz)
            =\sum_j\int_{\Omega} &p_j|\partial_jz|^2\diff x+k^2\norm z_0^2 
            -\int_{\Omega}\Big(\sum_j\partial_j(r_j\partial_jq)\Big)|z|^2 \diff x\\
            &+2\Ima\sum_{j,\ell}\int_{\Omega} b_jX_\ell(\partial_jz) 
            (\partial_{j\ell}\bar{z})\diff x+2\Ima\sum_j\int_{\Omega} b_j(\partial_jq)(\partial_jz) \overline z \diff x\\
            &+\int_{\Gamma_0} (x-x^\circ)\cdot \nu_{\Omega_0}|\partial_{\nu_{\Omega_0}}z|^2 \diff s.
        \end{aligned}
    \end{equation}
\end{lemma}
\begin{proof}
    Testing \eqref{eq:divergence} by $2Mz$ and taking the real part, we obtain
    \begin{equation} \label{eq:h-Mz}
        -2\Rea \sum_j (\partial_j(a_j\partial_jz),Mz)- 2\Rea (k^2z,Mz)= 2\Rea (h,Mz).
    \end{equation}
    Integrating by parts, the first term of the equality above becomes
    \begin{align*}
        -2\Rea \sum_j (\partial_j(a_j\partial_jz),Mz) &= 2\Rea \sum_j(a_j\partial_jz, \partial_j(Mz)) -2\Rea \sum_j\langle a_j(\partial_jz) \nu_j,Mz \rangle =: S_1+S_2. 
    \end{align*}
    First, by using the conditions $z = 0$ on $\partial \Omega$ and $X\cdot \nu = 0$ on $\partial B_L$, we obtain
    \begin{equation}\label{eq:S2}
        S_2 = -2\Rea \int_{\partial \Omega} (X\cdot \nu)\Big(\sum_j a_j\nu_j^2\Big) |\partial_{\nu} z|^2 \diff s = -2\int_{\Gamma_0}(X\cdot \nu)|\partial_{\nu}z|^2 \diff s.
    \end{equation}
    Second, noting $\partial_j (Mz) = X \cdot \nabla(\partial_j z) + (X'_j + q) \partial_j z + (\partial_j q) z$, we have
    \begin{align}
        S_1 &= 2\Rea \sum_j\int_{\Omega}a_j\partial_jz{(X\cdot\nabla (\partial_j \overline z) +(\partial_jq)\overline z)} \diff x + \sum_j \int_\Omega 2(X'_j+q)r_j |\partial_j z|^2 \diff x .
        \label{eq:S1}
    \end{align}
    Integrating by parts again, we get
    \begin{align*}
        \int_\Omega & a_j \partial_j z(X \cdot \nabla(\partial_j \overline z)) \diff x \\
        &= -\int_\Omega \nabla \cdot (a_j (\partial_j z) X) (\partial_j \overline z) \diff x + \int_{\partial\Omega} (X\cdot \nu) a_j |\partial_j z|^2 \diff s \\
        &= -\int_\Omega (\nabla \cdot X)a_j |\partial_j z|^2 \diff x - \int_\Omega (X_ja'_j \partial_j z + a_j X \cdot \nabla(\partial_j z)) \partial_j \overline z \diff x + \int_{\Gamma_0} (X\cdot\nu)|\partial_j z|^2 \diff s,
    \end{align*}
    which leads to
    \begin{equation*}
        \begin{aligned}
            &~2\Rea \int_\Omega a_j \partial_j z(X \cdot \nabla(\partial_j \overline z)) \diff x \\
            =&~
            \int_\Omega (\overline a_j - a_j) \partial_j \overline z (X \cdot \nabla(\partial_j z))  \diff x -\int_\Omega (\nabla \cdot X)a_j |\partial_j z|^2 \diff x -\int_\Omega X_ja'_j |\partial_j z|^2 \diff x + \int_{\Gamma_0} (X\cdot\nu)|\partial_j z|^2 \diff s \\
            =&~ 2 \Ima \sum_\ell \int_\Omega b_j X_\ell\partial_j z \partial_{j\ell}\overline z \diff x - \int_\Omega (\nabla \cdot X) r_j |\partial_j z|^2 \diff x - \int_\Omega X_j r'_j |\partial_j z|^2 \diff x + \int_{\Gamma_0} (X\cdot\nu)|\partial_j z|^2 \diff s.
        \end{aligned}
    \end{equation*}
    Similarly, we have
    \begin{equation*}
        \begin{aligned}
            2\Rea \sum_j \int_\Omega a_j \partial_j z(\partial_j q)\overline z \diff x = -\int_{\Omega} \sum_j (\partial_j(r_j\partial_j q))|z|^2 \diff x + 2\Ima \sum_j \int_{\Omega} b_j(\partial_j q) (\partial_j z) \overline{z}\diff x.
        \end{aligned}
    \end{equation*}
    Inserting these estimates into \eqref{eq:S1} gives
    \begin{align*}
        S_1 &= \sum_j\int_{\Omega} ((2X'_j-\nabla \cdot X+2q)r_j-X_jr'_j)|\partial_jz|^2 \diff x+\sum_j\int_{\Gamma_0}(X\cdot \nu) |\partial_j z|^2\diff s \\
        &\qquad -\int_{\Omega} \sum_j (\partial_j(r_j\partial_j q))|z|^2 \diff x +2 \Ima \sum_{j,\ell} \int_{\Omega} b_j X_\ell\partial_j z \partial_{j\ell}\bar{z}\diff x + 2\Ima \sum_j \int_{\Omega} b_j(\partial_j q) (\partial_j z) \overline{z}\diff x,
    \end{align*}
    which, combining \eqref{eq:S2} and noting $X=x-x^\circ$ and $\nu = - \nu_{\Omega_0}$ on $\Gamma_0$, yields
    \begin{equation}\label{eq:d2zMz}
        \begin{aligned}
            &\,-2\Rea \sum_j (\partial_j(a_j\partial_jz),Mz) \\
            =&\, \sum_j \int_\Omega p_j|\partial_j z|^2 \diff x + \int_{\Gamma_0} (x-x^\circ)\cdot \nu_{\Omega_0} |\partial_{\nu_{\Omega_0}} z|^2\diff s -\int_{\Omega} \Big(\sum_j \partial_j(r_j\partial_j q)\Big)|z|^2 \diff x \\
            &\,\qquad +2 \Ima \sum_{j,\ell} \int_{\Omega} b_j X_\ell\partial_j z \partial_{j\ell}\bar{z}\diff x + 2\Ima \sum_j \int_{\Omega} b_j(\partial_j q) (\partial_j z) \overline{z}\diff x. 
        \end{aligned}
    \end{equation}
    Finally, using $2\Rea (v X\cdot \nabla \overline v) = X \cdot \nabla |v|^2$ and noting $q = \frac{1}{2}(\nabla\cdot X-1)$, we get
    \begin{align}
        -2 \Rea(k^2z,Mz) &= k^2\int_\Omega (\nabla \cdot X - 2q)|z|^2 \diff x = k^2\|z\|^2_0. \label{eq:k2zMz}
    \end{align}
    The PML-type Rellich--Morawetz identity \eqref{eq:rellich} follows by inserting \eqref{eq:d2zMz} and \eqref{eq:k2zMz} into \eqref{eq:h-Mz}. This completes the proof of the lemma.
\end{proof}

\subsection{Completion of the proof of Theorem \ref{thm:stab}}\label{sec:proof:stab}
The proof consists of two steps. First, we consider the case $k\geq k_0$, where $k_0$ is a constant specified below. Second, we remove this restriction and complete the proof for all $k\geq 1$. 

{
We denote $
    C_0=3\big[ 2c_{\rm aux}(R+1)+(2R+1)c_{\rm aux}^2 \big],$
and let $P = 16C_0^2, \ \varepsilon = (8C_0)^{-1/2}$. 
}The constants $C_0$, $\varepsilon$, $P$, the function $q$, and the width $\rho$ of the strips $N_j$ are independent of $k$ but depend on the PML absorbing function. Moreover, {recalling the definitions of $M_\rho$ and $c_0$ in \eqref{eq:da2-b} and \eqref{eq:gain}, respectively,} we let 
\begin{align*}
    k_0 = \max\bigg\{ c_0,\, \varepsilon^{-2}M_\rho,\ \|q\|_\infty, \, 4\Big\|\sum_j \partial_j (r_j \partial_j q)\Big\|_\infty^{1/2},\, 32 \max_{j}\|b_j(\partial_j q)\|_\infty \bigg\}.
\end{align*}
In the first case, we assume that $k\geq k_0$.
By \eqref{eq:gain}, \eqref{eq:rellich}, and Lemma \ref{lem:bound}, we get
\begin{align*}
    \frac{1}{2} & \sum_j \int_\Omega |\partial_j z|^2 \diff x + P \sum_j\int_{N_j}|\partial_j z|^2 \diff x + k^2 \|z\|_0^2 + \int_{\partial\Omega_0}(x-x^\circ)\cdot\nu_{\Omega_0}|\partial_{\nu_{\Omega_0}}z|^2 \diff s \\
    &\leq c_0 \sum_j\int_\Omega b_j|\partial_j z|^2 \diff x + 2\Rea(h,Mz)+ \int_\Omega \Big(\sum_j\partial_j(r_j\partial_j q)\Big)|z|^2 \diff x\\
    &\qquad - 2\Ima\sum_{j,\ell}\int_{\Omega} b_jX_\ell(\partial_jz) (\partial_{j\ell}\bar{z})\diff x - 2\Ima\sum_j\int_{\Omega} b_j(\partial_jq)(\partial_jz) \overline z \diff x \\
    &\leq 2c_{\rm aux}(\|g\|_0 + N + \varepsilon^2 \|z\|_{1,k})(\|X\|_\infty + k^{-1}\|q\|_\infty)\|z\|_{1,k} + \Big\|\sum_j \partial_j (r_j \partial_j q)\Big\|_\infty k^{-2}\|z\|_{1,k}^2 \\
    &\qquad + (c_0 k^{-1} + 2 \|X\|_\infty)c_{\rm aux}^2 \varepsilon^{-2} (\|g\|_0 + N + \varepsilon^2\|z\|_{1,k})^2 + 2\max_j\|b_j(\partial_j q)\|_\infty k^{-1}\|z\|_{1,k}^2 \\
    &\leq 3\big[ 2c_{\rm aux}(R+1)+(2R+1)c_{\rm aux}^2 \big](\varepsilon^{-2}\|g\|_0^2 + \varepsilon^{-2}N^2 + \varepsilon^2 \|z\|_{1,k}^2) + \frac{1}{8}\|z\|_{1,k}^2,
\end{align*}
where we have used the condition $k\geq k_0$ in the last inequality. According to the {definitions} of $P$ and $\varepsilon$, it's easy to see that $C_0 \varepsilon^{-2} =  \frac{P}{2}$, and $ C_0\varepsilon^2 = \frac{1}{8}$.
Then, we arrive at
\begin{align*}
    \frac{1}{2}\|z\|_{1,k}^2 + P N^2 \leq C\|g\|_0^2 + \frac{1}{2}P N^2 + \frac{1}{4}\|z\|_{1,k}^2,
\end{align*}
which gives $\|z\|_{1,k} + N \lesssim \|g\|_0$. 
Then the $H^2$-estimate for $z$ follows from \eqref{est:D2z}. Therefore, we arrive at 
\begin{equation}\label{eq:k0-stab}
    \|z\|_{1,k} + k^{-1}\|D^2z\|_0 \ls\|g\|_0.
\end{equation}

Next, we consider the case  $1 \leq k\leq k_0$. We write $\mathcal{L}_k^{\rm PML}$ for the PML differential operator defined in \eqref{eq:PML-op} to make its dependence on $k$ explicit. 
Let $X:= H_0^1(\Omega)\cap H^2(\Omega)$, based on Assumption \ref{as:Csol} and Lemma \ref{apn:lem:global}, for $k\geq 1$, $\mathcal{L}_k^{\rm PML}: X \to L^2(\Omega)$ is a bounded bijection. 
For fixed $t\in[1,k_0]$, we have
\begin{equation}\label{eq:P-continuous}
 \|\mathcal{L}_k^{\rm PML}-\mathcal{L}_t^{\rm PML}\|_{X\mapsto L^2(\Omega)} \leq |k^2-t^2|\|B\|_{L^{\infty}(\Omega)}.
\end{equation}
A local Neumann series gives \(k\mapsto(\mathcal L_k^{\rm PML})^{-1}\) is continuous in operator norm. Compactness of $[1,k_0]$ yields a uniform bound for $\|(\mathcal{L}_k^{\rm PML})^{-1}\|_{L^2(\Omega)\mapsto X}$ on this interval. Combining with \eqref{eq:k0-stab},
we complete the proof.}
\qed

\begin{remark}
    Assumption \ref{as:Csol} is used only to establish the stability estimate for $1 \leq k \leq k_0$. For $k \geq k_0$, the a priori stability estimate \eqref{eq:k0-stab} can be established without assuming well-posedness. Indeed, this estimate implies uniqueness, and existence then follows from the Fredholm alternative.
\end{remark}



\subsection{Proof of Corollary \ref{thm:inf-sup}}
{
For the lower bound, we fix $0\ne w\in H_0^1(\Omega)$ and
let $z\in H_0^1(\Omega)$ solve the adjoint problem
$a(\phi,z)=(\Upsilon+1)k^2(\phi,w)$ for all $\phi\in H_0^1(\Omega)$, where $\Upsilon$ is defined in \eqref{eq:para}.
Theorem~\ref{thm:stab} thus gives $\|z\|_{1,k}\lesssim k^2\|w\|_0\le k\|w\|_{1,k}$.
Taking $\phi=w$, setting $v=\omega w+z$, and using \eqref{eq:weighted-garding}, we obtain
\[
\Rea a(w,v)\gtrsim\|\nabla w\|_0^2+k^2\|w\|_0^2 = \|w\|_{1,k}^2,\qquad
\|v\|_{1,k}\lesssim k\|w\|_{1,k},
\]
where we used $\omega\in W^{1,\infty}(\Omega)$ and $k\ge1$. This proves the lower bound $O(k^{-1})$.

For the upper bound, fix $0\ne\chi\in C_c^\infty(\Omega_1)$ and set $\psi(x)=\chi(x)e^{\mi kx_1}$.
Since $A=I$ and $B=1$ on $\supp\chi$,
integration by parts gives, for every $v\in H_0^1(\Omega)$, we have
\[
|a(\psi,v)|
=\big|\big(e^{\mi kx_1}(\Delta\chi+2\mi k\,\partial_1\chi),v\big)\big|
\lesssim k\|v\|_0\le\|v\|_{1,k}.
\]
As $\|\psi\|_{1,k}\ge k\|\chi\|_0$, choosing $w=\psi$ in \eqref{eq:inf-sup} yields the upper bound $O(k^{-1})$. This completes the proof. \qed
}

\subsection{Proof of Theorem \ref{thm:decomp}}\label{sec:proof_of_decomposition}

By Lemma \ref{apn:lem:global}, there exists an extension $Z=Ez \in H^2(\mathbb{R}^n)$ such that $Z|_{\Omega} = z$ and $\mathcal{P}^e Z -k^2 Z = G^e$ in $\mathbb{R}^n$, where $G^e=E(B^{-1}g)+R_{\mathcal{P}}z \in L^2(\mathbb{R}^n)$. We first decompose the extension $Z$ using a frequency cutoff and then obtain a decomposition of $z$ in $\Omega$ by restriction. 

Choose a cutoff function $\rho \in C_c^{\infty}(\mathbb{R}^n;[0,1])$ such that $\rho = 1$ when $|\xi|\leq 1$ and $\rho = 0$ when $|\xi| \geq 2$. 
For any fixed $\lambda >0$, similar to the Fourier cutoff technique developed in \cite{ms10}, we define
\begin{equation}
    \widehat{S_{\lambda}v}(\xi) = \rho({\xi}/{\lambda})\widehat{v}(\xi) \quad \forall v\in L^2({\mathbb{R}^n}),
\end{equation}
where $\widehat v$ is the Fourier transform of $v$.
It can also be written as a convolution with a kernel:
\begin{align}
    S_{\lambda}v = K_{\lambda} *v, \quad \text{where}\;\;
    { K_\lambda(x) = \lambda^n K(\lambda x) \;\;\text{and}\;\;
    K(x) = \frac{1}{(2\pi)^n} \int_{\mathbb{R}^n} e^{\mi x\cdot\xi} \rho(\xi) \diff\xi.} 
\end{align}
Plancherel's theorem gives $\|S_{\lambda}\|_{L^2\to L^2} \leq 1$ and $\|I-S_\lambda\|_{L^2 \to L^2} \leq 1$.

 
Let $[R,S]:=RS-SR$. The following estimates for the convolution-kernel commutator hold.
\begin{lemma} 
\label{lem:lowkchange}
   
     Let $\mcD$ be the differential operator as in \eqref{eq:D-op}. For any $d\in W^{1,\infty}(\mathbb{R}^n)$, there holds 
    \begin{align}
        \|[d,S_{\lambda}]v\|_{L^2(\mathbb{R}^n)} &\lesssim \lambda^{-1} \|\nabla d\|_{L^{\infty}(\mathbb{R}^n)}\|v\|_{L^2(\mathbb{R}^n)} \ \  \forall v \in L^2(\mathbb{R}^n); \label{eq:lowk-l2}\\
        \|[\mcD, S_\lambda]v\|_{L^2(\mathbb{R}^n)} &\ls (\|\nabla a\|_{L^\infty(\mathbb{R}^n)} + \|b\|_{L^\infty(\mathbb{R}^n)}) \|\nabla v\|_{L^2(\mathbb{R}^n)} + \|c\|_{L^\infty(\mathbb{R}^n)} \|v\|_{L^2(\mathbb{R}^n)}\ \  \forall v \in H^1(\mathbb{R}^n). \label{est:LS-commutator} 
    \end{align}
    
\end{lemma}
\begin{proof}
    A change of variables gives $\|K_\lambda\|_{L^1(\mathbb{R}^n)} = \|K\|_{L^1(\mathbb{R}^n)}$ and
    \begin{align}
        \int_{\mathbb{R}^n} |z||K_\lambda(z)| \diff z = \lambda^{-1} \int_{\mathbb{R}^n} |w||K(w)| \diff w, \qquad 
        \int_{\mathbb{R}^n} |z||\partial_r K_\lambda(z)| \diff z = \int_{\mathbb{R}^n} |w||\partial_r K(w)| \diff w. \label{eq:K}
    \end{align}
    By the definition of $K_{\lambda}$, we have
    \begin{equation}
        [d,S_{\lambda}]v(x) = \int_{{\mathbb{R}^n}}K_{\lambda}(x-y)(d(x)-d(y))v(y)\diff y. \notag
    \end{equation}
    Since $d \in W^{1,\infty}(\mathbb{R}^n)$, Young's convolution inequality and \eqref{eq:K} yield
    {
    \begin{align*}
        \|{[d,S_{\lambda}]}v\|_{L^2(\mathbb{R}^n)} & \leq \|\nabla d\|_{L^{\infty} ({\mathbb{R}^n})}\Big\|\int_{{\mathbb{R}^n}}|K_{\lambda}(x-y)||x-y||v(y)|\diff y\Big\|_{L^2(\mathbb{R}^n)}\\
        &\leq \lambda^{-1}\|\nabla d\|_{L^{\infty}({\mathbb{R}^n})}\|v\|_{L^2({\mathbb{R}^n})}\|wK(w)\|_{L^1({\mathbb{R}^n})}, 
    \end{align*}
    }
    which, together with the fact that $K$ is a Schwartz function, gives \eqref{eq:lowk-l2}.
    
    Similarly, for any $v \in C_c^\infty(\mathbb{R}^n)$, integration by parts yields
    \begin{align*}
        [a,S_\lambda]\partial_{rs} v(x) &= 
        - \int_{\mathbb{R}^n} \partial_{y_r} \big(K_\lambda(x-y)(a(x)-a(y))\big)\partial_s v(y) \diff y \\
        &= \int_{\mathbb{R}^n} \bigl( \partial_r K_\lambda (x-y) (a(x)-a(y)) + K_\lambda(x-y)\partial_r a(y)\bigr) \partial_s v(y) \diff y, 
    \end{align*}
    hence, we have
    \begin{align*}
        \|[a,S_\lambda]\partial_{rs} v\|_{L^2(\mathbb{R}^n)} \ls \|\nabla a\|_{L^\infty(\mathbb{R}^n)} \bigg( \int_{\mathbb{R}^n}|z||\partial_r K_\lambda (z)| \diff z + \|K_\lambda\|_{L^1(\mathbb{R}^n)} \bigg) \|\partial_s v \|_{L^2(\mathbb{R}^n)}. 
    \end{align*}
    Moreover, since $\|S_{\lambda}\|_{L^2\to L^2} \leq 1$, 
    \begin{align*}
        \|[b_r,S_\lambda]\partial_r v\|_{L^2(\mathbb{R}^n)} &= \|b_r S_\lambda (\partial_r v) - S_\lambda (b_r \partial_r v)\|_{L^2(\mathbb{R}^n)} \leq 2\|b_r\|_{L^\infty(\mathbb{R}^n)} \|\partial_r v\|_{L^2(\mathbb{R}^n)}.
    \end{align*}
    Likewise, $\|[c,S_\lambda] v\|_{L^2(\mathbb{R}^n)} \leq 2 \|c\|_{L^\infty(\mathbb{R}^n)} \|v\|_{L^2(\mathbb{R}^n)}$. The commutator satisfies
    \begin{align}
        [\mcD, S_\lambda] v = -\sum_{r,s} [a_{rs}, S_\lambda]\partial_{rs}v + \sum_r [b_r,S_\lambda]\partial_r v + [c,S_\lambda] v.
    \end{align}
    Summing the above  estimates proves \eqref{est:LS-commutator}. This completes the proof.
\end{proof}

For any given constant $\Lambda>0$, let $S:=S_{\Lambda k}$ and $Q:=I-S$, where $I$ denotes the identity operator. 
Then the extension $Z$ is decomposed into an elliptic part and an analytic part by:
\begin{align}
    Z = Z_{\mathcal{E}} + Z_{\mathcal{A}}, \quad \text{where}\;\; Z_{\mathcal{E}}:=QZ \;\;\text{and}\;\; Z_{\mathcal{A}} := SZ. \label{eq:Z-decomposition}
\end{align}
The following lemma shows that the elliptic part $Z_{\mathcal E}$ admits a stability estimate with improvement of one-order in $k$, while the analytic part $Z_{\mathcal A}$ is smooth.
\begin{lemma}\label{lem:Z-decomposition}
    There exists a sufficiently large constant $\Lambda$, independent of $k$, such that the decomposition satisfies the following stability estimates:
    \begin{align}\label{eq:highk-stab}
        \|Z_{\mathcal{E}}\|_{H^j(\mathbb{R}^n)}  \lesssim k^{j-2}\|g\|_0 \quad\forall j=0,1,2;\qquad
        \|Z_{\mathcal{A}}\|_{H^j(\mathbb{R}^n)} \lesssim k^{j-1}\|g\|_0 \quad\forall j\in \mathbb{N}_0.
    \end{align}
\end{lemma}
\begin{proof}
    As $\supp \widehat{Z_{\mathcal{A}}} \subseteq \{\xi:|\xi|\leq 2\Lambda k\}$, Plancherel's theorem, \eqref{apn:eq:extension}, and stability estimate \eqref{eq:stability} yield
    \begin{equation}
        \| D^{\alpha}Z_{\mathcal{A}} \|_{L^2({\mathbb{R}^n})} \leq (2\Lambda k)^{|\alpha|}\|Z\|_{L^2({\mathbb{R}^n})} \lesssim k^{|\alpha|-1}\|g\|_0 \quad \forall \alpha \in \mathbb{N}_0^n.
    \end{equation}

    It suffices to estimate $Z_{\mathcal{E}}$. First, $Z_{\mathcal{E}}$ satisfies the following equation:
    \begin{align}
        {\mathcal{P}}^e Z_{\mathcal{E}} = Q{ \mathcal{P}}^e Z + [{\mathcal{P}}^e,Q]Z = QG^e +k^2Z_{\mathcal{E}} - [{ \mathcal{P}}^e,S] Z.
    \end{align}
    By the regularity estimate {\eqref{eq:D2stab}} and {\eqref{est:LS-commutator} in Lemma \ref{lem:lowkchange}}, we have
    \begin{align*}
        \|Z_{\mathcal{E}}\|_{H^2(\mathbb{R}^n)} \lesssim \|QG^e\|_{L^2(\mathbb{R}^n)} + k^2 \|Z_{\mathcal{E}}\|_{L^2(\mathbb{R}^n)} + \|Z\|_{H^1(\mathbb{R}^n)}.
    \end{align*}
    Noting $\widehat{Z_{\mathcal{E}}} = 0$ when $|\xi| \leq \Lambda k$, the high-frequency support yields  
    \begin{align}
        \|Z_{\mathcal{E}}\|_{H^j(\mathbb{R}^n)} \leq (\Lambda k)^{j-s} \|Z_{\mathcal{E}}\|_{H^s(\mathbb{R}^n)} \quad \text{for }0 \leq j \leq s \leq 2. \label{est:Z-high-frequency}
    \end{align}
    Then, for sufficiently large $\Lambda$, using \eqref{apn:eq:extension}--\eqref{est:Ge} and the stability estimate \eqref{eq:stability}, we get
    \begin{align}
        \|Z_{\mathcal{E}}\|_{H^2(\mathbb{R}^n)} 
        \lesssim \|QG^e\|_{L^2(\mathbb{R}^n)} + \|Z\|_{H^1(\mathbb{R}^n)}
        \lesssim \|g\|_0.   \label{est:QZ-H2}
    \end{align}
    This, together with \eqref{est:Z-high-frequency}, completes the proof.
\end{proof}


Finally, we obtain the decomposition of the PML solution $z$ by restriction:  
\begin{equation}\label{eq:zz-decomposition}
    z = z_{\mathcal{E}} + z_{\mathcal{A}}, \quad\text{where}\;\; 
    z_{\mathcal{E}} := Z_{\E}|_{\Omega} \;\;\text{and}\;\; z_{\mathcal{A}}:=Z_{\mathcal{A}}|_{\Omega}.  
\end{equation}
Lemma \ref{lem:Z-decomposition} then yields \eqref{eq:ze}--\eqref{eq:za}. The proof of Theorem \ref{thm:decomp} is complete. \qed

\section{FEM and Preasymptotic Error Analysis}\label{sec:fem}
\subsection{FEM}

Let $\{\mathcal{T}_h\}$ be a quasi-uniform, $\partial B_l$-interface-fitted, and shape-regular family of triangulations of $\Omega$ consisting of curvilinear triangles in two dimensions or curved tetrahedra in three dimensions. For any element $K \in \mathcal{T}_h$ and edge or face $e \subset \partial K$, we define $h_K := \operatorname{diam}(K)$ and $h_e := \operatorname{diam}(e)$, and let $h := \max_{K \in \mathcal{T}_h} h_K$ denote the mesh size. Then we have $h \eqsim h_K \eqsim h_e$. {In this section, we further assume that the PML absorbing function $\sigma_j \in W^{2,\infty}(K)$ for every $K\in\mathcal{T}_h$.}

For any fixed integer $p \geq 1$, let $\widehat{K}$ be the reference element and
$F_K \colon \widehat{K} \to K$ the corresponding element map
for $K \in \mathcal{T}_h$. 
We assume that these maps satisfy
the following estimates:
\begin{equation}\label{est:FK}
    |\operatorname{det}DF_K| \approx h_K^n, \quad
    \|DF_K\|_{\infty} \lesssim h_K, \quad
    \|DF_K^{-1}\|_{\infty} \lesssim h_K^{-1}, \quad
    \|D^rF_K\|_{\infty} \lesssim h_K^r
    \quad (2 \leq r \leq p+1).
\end{equation}
Such maps may be obtained by refining the macro elements {when $\Gamma_0 = \emptyset$
or $\Gamma_0$ is of class piecewise-$C^{p+1}$;} see, e.g.,~\cite[\S~5]{ms10}.
The finite element space of order $p$ is defined by
\[
V_h :=
\left\{
    v_h \in H_0^1({\Omega})
    \,\middle|\,
    (v_h|_K) \circ F_K \in \mathcal{P}_p(\widehat{K})
    \quad \text{for all } K \in \mathcal{T}_h
\right\},
\]
where $\mathcal{P}_p(\widehat{K})$ denotes the space of all polynomials
of total degree at most $p$ on $\widehat{K}$. 
Then the FEM for \eqref{eq:original} reads as: find $u_h \in V_h $ such that  
\begin{equation}\label{eq:FEM}
    a(u_h,v_h) = {(f,v_h)_{\Omega_1}} \quad \forall v_h \in V_h.
\end{equation}


Let \(\widehat I_h\) denote the Lagrange interpolation operator \cite{bs08} on the reference element $\widehat{K}$ and define
\begin{equation}\notag
    (I_hv)|_K :=[ \widehat I_h(v\circ F_K)] \circ F_K^{-1}.
\end{equation}
If \(v\) vanishes on \(\partial\Omega\), then \(I_hv\in V_h\). {The standard interpolation error estimates \cite{bs08} and \eqref{est:FK} yield
}
\begin{equation}\label{eq:Ih}
    \|v-I_hv\|_0 + h\|v-I_hv\|_1  \lesssim h^s \|v\|_{s} \quad \forall v\in H^s(\Omega), \;\; s=2,\cdots,p+1.
\end{equation}

{Recalling the multiplier $\omega = e^{-i\theta}/\bar B$, the following super-approximation estimate is proved in}, e.g., \cite[Theorem 1]{brenner20}, \cite[Lemma 3.6]{lqxy24}, or \cite[Lemma 4.6]{gs26a}.
\begin{lemma}[Super-approximation]
\label{lem:multiplier}
    For {$\chi\in\{\omega,\omega^{-1}\}$} and $v_h\in V_h$, we have ${I_h}(\chi v_h)\in V_h$ and
    \[
        \norm{\chi v_h-{I_h}(\chi v_h)}_0
        +h\norm{\nabla(\chi v_h-{I_h}(\chi v_h))}_0
        \lesssim h^2\norm{v_h}_1.
    \]
    Consequently, if $kh\le1$, then
    \begin{equation}
        \norm{\chi v_h-{I_h}(\chi v_h)}_{1,k}
        \lesssim h\norm{v_h}_{1,k}.
        \label{eq:superapprox}
    \end{equation}
\end{lemma}

In this lemma, we only use the lowest-order estimate in \cite[Theorem 1]{brenner20}. Although stated for smooth multipliers, this case only requires derivatives up to order two and extends to elementwise \(W^{2,\infty}\)-multipliers by a standard regularization argument, for which $\sigma_j$ suffices.

\subsection{The elliptic operator}

Let $\{(\lambda_j,\phi_j)\}_{j=1}^\infty$ be the real Dirichlet eigenpairs of operator $\mcL := -\Delta$, with the eigenfunctions $\{\phi_j\}$ orthonormal in $L^2(\Omega)$. Thus, $\phi_j\in H_0^1(\Omega)$ satisfies 
\begin{align}
    \mcL\phi_j=\lambda_j\phi_j
    \quad\text{in }\Omega, \label{eq:Lphi}
\end{align}
in the weak sense. For $v\in H^1_0(\Omega)$, testing $\mcL v$ by $v$ gives $\|\nabla v\|^2_0 = {\sum_{j=1}^\infty} \lambda_j|(v,\phi_j)|^2$. 
{Applying the extension constructed in Proposition \ref{thm:extension} further yields $\phi_j\in H^2(\Omega)\cap H_0^1(\Omega)$.}


{Recalling the definition of $\Upsilon$ in \eqref{eq:para}, we define
\begin{align*}
    \mu = \frac{4(\Upsilon +1)}{c_*}.
\end{align*}}
Next, we introduce the following spectral truncation operator $T_k$ on $L^2(\Omega)$ (cf. \cite{lw25,gs25}):
\begin{equation}
    T_k v = \sum_{\lambda_j \leq  \mu k^2} (v,\phi_j)\phi_j \quad \forall v \in L^2(\Omega).\label{eq:Tk}
\end{equation}

{The spectral correction follows the method of \cite[Section 3.2, (3.16)]{lw25}, which uses eigenmodes of the real
part of the PML form. Here we use Dirichlet Laplace eigenmodes and include the mass coefficient and phase so that the correction is positive when tested against $\omega v$. 
Define}
\begin{equation}
    b(u,v) = a(u,v) + (\Upsilon +1)e^{-i\theta}k^2(BT_ku,v).\label{eq:bform}
\end{equation}
By \eqref{eq:weighted-garding}, we have 
\begin{align*}
    \Rea b(v,\omega  v) &\geq \frac{ c_* }{2}\|\nabla v\|_0^2-\Upsilon k^2\|v\|^2_0 +(\Upsilon +1)k^2(T_kv,v)\\
    &\geq \frac{ c_* }{4}\|\nabla v\|_0^2 + \frac{ c_* }{4}\|\nabla(I-T_k)v\|_0^2-\Upsilon k^2\|(I-T_k)v\|^2_0 +k^2\|T_kv\|_0^2,
\end{align*}
{noting $\|\nabla(I-T_k)v\|_0^2 = \sum_{\lambda_j > \mu k^2 }\lambda_j|(v,\phi_j)|^2 \geq \mu k^2 \|(I-T_k)v\|_0^2$ and \eqref{eq:para},} we get
\begin{equation}\label{eq:c-ellpticity}
    \begin{aligned}
        \Rea b(v,\omega  v) &\geq \frac{ c_* }{4}\|\nabla v\|_0^2+k^2\|T_kv\|^2_0 + \Big(\frac{ c_*  \mu  }{4}-\Upsilon \Big)k^2\|(I-T_k)v\|_0^2 \\
            &\geq \frac{ c_* }{4}\|\nabla v\|_0^2+k^2\|v\|_0^2 \,\gtrsim \|v\|_{1,k}^2
    \end{aligned}
\end{equation}
for all $v\in H_0^1(\Omega)$, which implies that $b(\cdot,\omega \cdot)$ is coercive. 

Finally, for each $v\in H_0^1(\Omega)$, we define the elliptic projection {$R_h v \in V_h$} by
\begin{align}
    { 
    b(v_h,R_h v)=b(v_h,v)
    \quad \forall v_h\in V_h.} \label{eq:elliptic-op}
\end{align}
The error estimates for the elliptic operator will be proved in Lemma \ref{lem:discrete-projections}.

\subsection{Some auxiliary results}

{Denote the range of $T_k$ by $\operatorname{ran} T_k := \{T_k v : v\in L^2(\Omega)\} \subset L^2(\Omega)$. 
For any $q \in \operatorname{ran} T_k$, we write $q=\sum_{\lambda_j \leq \mu k^2}(q,\phi_j)\phi_j$ and use \eqref{eq:Lphi} to get}
\begin{equation}
    \|\mcL q\|_0 \leq  \mu  k^2\|q\|_0, \qquad \|q\|_1 \lesssim k\|q\|_0. \label{est:Lq}
\end{equation}
 

\begin{lemma}\label{lem:Tkq-stability}
    Let $E$ be the extension operator defined in Proposition \ref{thm:extension} and {$Q=I-S_{\Lambda k}$ {be} the high-frequency cutoff  defined in Section \ref{sec:proof_of_decomposition}.} For a fixed sufficiently large {$\Lambda$}, it holds 
    \begin{equation}\label{eq:Tkq-stability}
        {\| Q Eq\|_{L^2(\mathbb{R}^n)} 
        \lesssim k^{-1}\|q\|_0 \quad \forall q\in \operatorname{ran} T_k.}
    \end{equation}
\end{lemma}
\begin{proof}
    Recall that $S=S_{\Lambda k}$, let $\mcL^e$ be the extended operator of $\mcL$. 
    From \eqref{eq:extension:D}, we have
    \begin{equation}\notag
        \mcL^e Q Eq =  Q \mcL^eEq-[\mcL^e,S]Eq =  Q E(\mcL q) + {Q R_{\mathcal{L}}q} -[\mcL^e,{S}]Eq.
    \end{equation}
    According to {\eqref{eq:extension:D}, \eqref{est:LS-commutator}, and \eqref{est:Lq}},
    we have
    \begin{align*}
        \| {Q R_{\mathcal{L}}q} -[\mcL^e,S]Eq \|_{L^2({\mathbb{R}^n})} 
        &\lesssim \|q\|_1 \lesssim k\|q\|_0.
    \end{align*}
    For simplicity, we write $w=QEq$ and denote the operator norm of $QE$ by
    \begin{align*}
        M_{QE} := \sup_{\substack{q \in \operatorname{ran}T_k\\ \|q\|_0 = 1}}\| Q Eq\|_{L^2({\mathbb{R}^n})}.
    \end{align*}
    {Combining the estimates above with \eqref{est:Lq}}, we get
    \begin{align*}
        \|\mcL^e w\|_{L^2(\mathbb{R}^n)} &\lesssim (\mu k^2 M_{QE} + k)\|q\|_0. 
    \end{align*}
    Noting $\widehat{w}(\xi) = 0$ when $|\xi| \leq \Lambda k$, and then applying {\eqref{eq:D2stab}}, it holds, for any $q \in \operatorname{ran} T_k$, that
    \begin{align}
        (\Lambda k)^2 \|w\|_{L^2(\mathbb{R}^n)} \ls\|D^2 w\|_{L^2(\mathbb{R}^n)} \ls \|\mathcal{L}^e w\|_{L^2(\mathbb{R}^n)} + \|w\|_{L^2(\mathbb{R}^n)} \ls ((\mu k^2+1) M_{QE} + k ) \|q\|_0. \label{est:wq}
    \end{align}
    Then, from the definition of $M_{QE}$, we have
    \begin{align*}
        M_{QE} \ls (\Lambda k)^{-2}(\mu k^2+1) M_{QE} + 1/k,
    \end{align*}
    which, for sufficiently large $\Lambda$, yields $M_{QE} \ls 1/k$. Hence, 
    we get
    \begin{align}
        \|w\|_{L^2(\mathbb{R}^n)} = \|QE q\|_{L^2(\mathbb{R}^n)} \ls M_{QE} \|q\|_0 \ls k^{-1}\|q\|_0. \label{est:WEq-l2}
    \end{align}
    {This completes the proof.}
\end{proof}

\begin{remark}
    In \cite[\S~3.3.4]{glsw23}, the authors show that, away from the scattering region, a smooth spectral cutoff admits a low-frequency Fourier representation up to an $O(k^{-N})$ remainder for every $N>0$. 
    This localized result does not directly cover the full-space estimate for the reflected extension considered here.
    In this paper, we prove an $O(k^{-1})$ bound in $L^2(\mathbb R^n)$ for the high-frequency Fourier component after applying a sharp Dirichlet Laplace cutoff and reflecting across both boundaries.
\end{remark}

\begin{lemma}\label{lem:stab-w}
    For any $q\in L^2(\Omega)$, let $w\in H^1_0(\Omega)$ solve $b(w,v) = (BT_kq,v)$ for all $v \in H^1_0(\Omega)$. Then there exists a splitting $w = w_{\E} + w_{\mathcal{A}}$ with
    \begin{alignat}{2}
        \|w_{\mathcal E}\|_{j} &\lesssim k^{j-3} \|q\|_0, &\quad &j=0,1,2;\label{eq:we} \\
        \|w_{\mathcal{A}}\|_{j} &\lesssim k^{j-2} \|q\|_0, & &j \in \mathbb{N}_0.\label{eq:wa}
    \end{alignat}
Consequently, if $kh\leq 1$, there holds
\begin{equation}\label{eq:interpolant-w}
    \inf_{v_h \in V_h}\|w-v_h\|_{1,k} \lesssim k^{-1}(h+k^ph^p)\|q\|_0.
\end{equation}
\end{lemma}
\begin{proof}
    Taking $v = \omega w$ and applying the coercivity \eqref{eq:c-ellpticity} gives
    \begin{equation}\notag
        \|w\|^2_{1,k} \lesssim \Rea b(w,\omega w) \lesssim  \|T_k q\|_0 \|w\|_0 \lesssim k^{-1}\|q\|_0\|w\|_{1,k},
    \end{equation}
    which yields $\|w\|_{1,k}\lesssim k^{-1}\|q\|_0$ and hence, $\|w\|_0 \lesssim k^{-2}\|q\|_0$.

    From \eqref{eq:bform}, we rewrite the equation of $w$ in the weak sense as
    \begin{equation*}
        -\nabla \cdot (A\nabla w)-k^2Bw = Br \quad \text{in }\Omega,
    \end{equation*}
    where $r:=T_k(q-(\Upsilon +1) k^2e^{-i\theta}w) \in \operatorname{ran} T_k$. It holds that $\|r\|_0 \lesssim \|q\|_0$. By \eqref{eq:normalized-T}, $w\in H_0^1(\Omega)$ is the solution to $\mathcal{P} w - k^2 w= r$. 
    Theorem \ref{thm:stab} shows that $w \in H^2(\Omega)$. 
    
    By Lemma \ref{apn:lem:global} and \eqref{apn:eq:extension}, there exists an extension $W=Ew$ such that $(\mathcal{P}^e - k^2)W = Er+R_{\mathcal{P}}w$. 
    Similar to the proof of \eqref{est:QZ-H2}, we have
    \begin{align*}
        \|QW\|_{H^2(\mathbb{R}^n)} \ls \|Q(Er+R_\mathcal{P}w)\|_{L^2(\mathbb{R}^n)} + \|W\|_{H^1(\mathbb{R}^n)} \ls \|QEr\|_{L^2(\mathbb{R}^n)} + \|w\|_1 \ls k^{-1}\|q\|_0,
    \end{align*}
    where we have used \eqref{eq:Tkq-stability} in the last inequality. 
    Then the high-frequency support of $\widehat{QW}$ yields 
    \begin{align*}
        \|QW\|_{H^j(\mathbb{R}^n)} \ls k^{j-2} \|QW\|_{H^2(\mathbb{R}^n)} \ls k^{j-3} \|q\|_0, \quad j=0,1,2,
    \end{align*}
    which gives \eqref{eq:we} by restriction $w_\mathcal{E} := QW|_{\Omega}$. 

    Additionally, \eqref{eq:wa} follows from the restriction $w_\mathcal{A} := SW|_{\Omega}$ and the fact that
    \begin{align*}
        \|SW\|_{H^j(\mathbb{R}^n)} \ls k^{j} \|W\|_{L^2(\mathbb{R}^n)} \ls k^{j} \|w\|_0 \ls k^{j-2}\|q\|_0, \quad j \in \mathbb{N}_0.
    \end{align*}
    
    Finally, let $v_h=I_h w_\mathcal{E} + I_h w_\mathcal{A}\in V_h$. Then the error estimate \eqref{eq:interpolant-w} follows directly from \eqref{eq:Ih}.
\end{proof}
{The following lemmas establish the error estimates for the elliptic projection.}

\begin{lemma}
\label{lem:discrete-projections}
    There exists $h_0>0$, independent of $k$, such that if $h\le h_0$ and
    $kh\le1$, then
    the elliptic projection operator $R_h$, defined in \eqref{eq:elliptic-op}, 
    is well-defined and satisfies
    \begin{equation}
        {\norm{v-R_hv}_{1,k}\lesssim \inf_{v_h\in V_h}\|v-v_h\|_{1,k},} 
        \quad \forall v\in H^1_0(\Omega).
        \label{eq:interpolant-projection}
    \end{equation}
\end{lemma}

\begin{proof}
    For any $v_h \in V_h$, by the boundedness of $\omega=e^{-\mi\theta} / \overline{B}$, \eqref{eq:c-ellpticity}, and Lemma~\ref{lem:multiplier}, we have
    \begin{align*}
        \|v_h\|_{1,k}^2 \ls \|\omega^{-1} v_h\|_{1,k}^2 &\ls \Rea b(\omega^{-1} v_h, v_h) \\
        &= \Rea b(\omega^{-1}v_h - I_h(\omega^{-1}v_h),v_h) + \Rea b(I_h(\omega^{-1}v_h),v_h) \\
        &\ls h\|v_h\|_{1,k}^2 + \Rea b(I_h(\omega^{-1}v_h),v_h),
    \end{align*}
    which, for $h\leq h_0$ with some $h_0>0$, yields
    \begin{align}
        \|v_h\|_{1,k}^2 \ls \Rea b(I_h(\omega^{-1}v_h),v_h). \label{est:infsup}
    \end{align}

    Furthermore, denote $\theta_h = R_h v - v_h$, using \eqref{est:infsup} with $v_h=\theta_h$ yields
    \begin{align*}
        \|\theta_h\|_{1,k}^2 \ls \Rea b(I_h(\omega^{-1}\theta_h),\theta_h) = \Rea b(I_h(\omega^{-1}\theta_h),v-v_h) \ls \|\theta_h\|_{1,k} \|v-v_h\|_{1,k}.
    \end{align*}
    Applying the triangle inequality, and taking the infimum, we arrive at \eqref{eq:interpolant-projection}. 
\end{proof}

\begin{lemma}\label{lem:truncation-interpolant}
    Under the conditions of {Lemma \ref{lem:discrete-projections},} 
    there holds
     \begin{alignat}{1}     
         \big\|T_k(\overline{B}(v-{R_h}v))\big\|_0 \lesssim k^{-1}(h+k^ph^p)\|v-{R_h}v\|_{1,k}\quad \forall v\in H^1_0(\Omega).\label{eq:truncation-interpolant-right}
    \end{alignat}
\end{lemma}
\begin{proof}
    Denote $\xi = v-R_hv$ and let {$q=T_k \overline{B}\xi$}. 
    Let $w\in H_0^1(\Omega)$ solve $b(w,\phi) = (BT_kq,\phi)$ for all $\phi \in H^1_0(\Omega)$. Taking $\phi=\xi$ and using orthogonality, we have
    \begin{align*}
        {\|q\|_0^2 
        = (T_kq,q) = (T_kq, \overline{B}\xi)} = (B T_k q,\xi) = b(w,\xi) = b(w-v_h,\xi) \ls k^{-1}(h+k^ph^p) {\|q\|_0} \|\xi\|_{1,k},
    \end{align*}
    where we have used \eqref{eq:interpolant-w} in Lemma \ref{lem:stab-w} in the last inequality. This completes the proof.
\end{proof}

{The duality argument in Lemma \ref{lem:truncation-interpolant} follows the spectral projection approach of \cite[Lemma 4.7]{lw25} for radial PML. 
The main difference is that the spectral truncation operator $T_k$ is applied to the product of $\overline{B}$ and the adjoint error, as required by the corrected sesquilinear form. }

\subsection{Preasymptotic error estimates}
\begin{theorem}\label{thm:preasymtotic-error}
    Let $\hat{u}$ and $u_h$ be the truncated PML solution to \eqref{eq:original} and the FEM solution to \eqref{eq:FEM}, respectively. There exists a positive constant $C_p$ independent of $k$, $h$, and {$f$} such that if
    \begin{equation}
        k^{2p+1}h^{2p} \leq C_p, \label{as:khp}
    \end{equation}
    then the following error estimates hold
    \begin{align}
        \|\hat{u}-u_h\|_0 &\lesssim (h+k^ph^p) \inf_{v_h \in V_h} \|\hat u - v_h\|_{1,k}, 
        \label{eq:error-L2} \\
        \|\hat{u}-u_h\|_{1,k}& \lesssim 
        (1+ k^{p+1}h^p) \inf_{v_h \in V_h} \|\hat u - v_h\|_{1,k}.
        \label{eq:error-energy}
    \end{align}
\end{theorem}
\begin{proof}
    Denote $\xi=\hat u - u_h$. 
    Let $z\in H_0^1(\Omega)$ be the solution to the dual PML equation 
    \begin{align}
        a(v,z) = (v,\xi) \quad \forall v \in H_0^1(\Omega). \label{eq:dual}
    \end{align}
    Thus, the conjugate of $z$, denoted by $z^*$, is the solution to the PML equation \eqref{eq:PML:z} with source $g=\xi^*$. Hence, $z \in H^2(\Omega)$ and has a decomposition given in Theorem \ref{thm:decomp}. Therefore, by \eqref{eq:interpolant-projection},
    $z$ satisfies the following projection error estimate:
    \begin{align}
        \|z-R_h z\|_{1,k} \ls \|z_\mathcal{E} - I_h z_\mathcal{E}\|_{1,k} + \|z_\mathcal{A} - I_h z_\mathcal{A}\|_{1,k} \ls (h + k^ph^p) \|\xi\|_0. \label{est:z-Rhz}
    \end{align}

    Next, taking $v=\xi$ in \eqref{eq:dual}, using \eqref{est:z-Rhz}, {the self-adjointness of $T_k$ and \eqref{eq:truncation-interpolant-right},} we have
    \begin{align*}
        \|\xi\|_0^2 = a(\xi, z) &= a(\xi, z- R_h z)\\
        &=b(\hat u - v_h, z-R_hz) -(\Upsilon+1)e^{-\mi\theta} k^2 (BT_k \xi, z-R_hz) \\
        &\ls (h + k^ph^p) \|\xi\|_0 \inf_{v_h \in V_h} \|\hat u-v_h\|_{1,k} + k^2 \big|\big( \xi, T_k (\overline{B}(z-R_hz) )\big)\big| \\
        &\ls (h + k^ph^p) \|\xi\|_0 \inf_{v_h \in V_h} \|\hat u-v_h\|_{1,k} + k(h + k^ph^p)^2 \|\xi\|_0^2.
    \end{align*}
   {Noting $k(h+k^ph^p)^2 \leq 2kh^2+2k^{2p+1}h^{2p}\leq 2C^{1/p}_p +  2C_p$,} for a sufficiently small $C_p$, we get
    \begin{align*}
        \|\xi\|_0 \ls (h + k^ph^p) \inf_{v_h \in V_h} \|\hat u-v_h\|_{1,k},
    \end{align*}
    which gives \eqref{eq:error-L2}. 
    
    Recalling that $\omega = e^{-\mi\theta}/\overline{B}$, using \eqref{eq:c-ellpticity} and the orthogonal projection property of $T_k$, we have
    \begin{align}
        \|\xi\|_{1,k}^2 \ls \Rea b(\xi, \omega\xi) &= \Rea a(\xi, \omega\xi) + (\Upsilon+1) k^2 (T_k\xi,\xi) \ls |\Rea a(\xi,\omega\xi)| + k^2\|\xi\|_0^2. \label{est:xi-energy}
    \end{align}
    For any $v_h \in V_h$, denote $\xi = (\hat u - v_h) + (v_h - u_h) =: \rho + \theta_h$. By Galerkin orthogonality and \eqref{eq:superapprox},
    \begin{align*}
        \Rea a(\xi,\omega\xi) &= \Rea a(\xi,\omega\rho+\omega\theta_h - I_h(\omega\theta_h)) \\
        &\ls \|\xi\|_{1,k} (\|\rho\|_{1,k} + h \|\theta_h\|_{1,k}) \ls \|\xi\|_{1,k} (\|\rho\|_{1,k} + h \|\xi\|_{1,k}).
    \end{align*}
    Inserting this into \eqref{est:xi-energy} yields
    \begin{align*}
        \|\xi\|_{1,k} \ls \inf_{v_h\in V_h}\|\hat u-v_h\|_{1,k} + k\|\xi\|_0,
    \end{align*}
    which, together with \eqref{eq:error-L2}, gives \eqref{eq:error-energy}.
    This completes the proof.
\end{proof}

\begin{corollary}
    Similar to \eqref{est:z-Rhz}, the PML solution $\hat u \in H^2(\Omega)\cap H_0^1(\Omega)$ to \eqref{eq:PML} satisfies 
    \begin{align}
        \inf_{v_h \in V_h} \|\hat u - v_h\|_{1,k} 
        \ls (h+k^ph^p) \|f\|_{L^2(\Omega_1)}.
    \end{align}
    Theorem \ref{thm:preasymtotic-error} further gives 
    \begin{align*}
        \|\hat{u}-u_h\|_0 \lesssim (h^2+k^{2p}h^{2p})\|f\|_{L^2(\Omega_1)} \quad\text{and}\quad
        \|\hat{u}-u_h\|_{1,k} \lesssim 
        (h+(kh)^p+ k^{2p+1}h^{2p}) \|f\|_{L^2(\Omega_1)}.
    \end{align*}
    Combining this with the PML convergence estimate \eqref{est:convergence}, we finally arrive at
    \begin{align}
        \|u - u_h\|_{1,k, \Omega_1} \ls (h +(kh)^p + k^{2p+1}h^{2p} + k^{n-3}e^{-2 k\tau}) \|f\|_{L^2(\Omega_1)}. \label{error-bound}
    \end{align}
\end{corollary}

\begin{remark}
    The error bound in \eqref{error-bound} consists of four terms. The first two together bound the best-approximation error for the UPML solution, which in general has only $H^2$-regularity. The first term, $O(h)$, comes from approximating its elliptic part, and the second from the $p$-th order finite element approximation of the analytic part. 
    The third term, \(O(k(kh)^{2p})\), bounds the pollution error and arises from estimating the \(k\)-weighted \(L^2\)-error by duality, with the approximation of the oscillatory parts of the primal and adjoint solutions each contributing a factor of \((kh)^p\). 
    The last term represents the exponentially small UPML truncation error.
\end{remark}

\begin{remark}
    Suppose that $f\in H^{p-1}(\Omega)$ is
    compactly supported in $\Omega_1$ and that each absorption function $\sigma_j$ is piecewise $W^{p,\infty}$ and $\Gamma_0$ is of class $C^{p,1}$. Following the arguments in \cite{ho14}, we obtain $\hat{u}_\E|_K \in H^{p+1}(K)$ for each $K \in \mathcal{T}_h$. The higher-order interpolation estimate then bounds the contribution of the elliptic part to the best-approximation error by a term of order \((kh)^p\) in place of the \(O(h)\) term; see, e.g., \cite{lw25}.
\end{remark}
\begin{corollary}
    Under the conditions of Theorem \ref{thm:preasymtotic-error},
    the FEM \eqref{eq:FEM} is well-defined and satisfies
    \begin{align}
        \|u_h\|_{1,k} \ls \|f\|_{L^2(\Omega_1)}.
    \end{align}
\end{corollary}

\section{Numerical experiments}\label{sec:num}
In this section, we simulate the Helmholtz problem \eqref{eq:model}, which is first truncated by \eqref{eq:PML} and then discretized by the FEM \eqref{eq:FEM}. All the codes are written in Firedrake\cite{firedrake}.

The physical region is $[-l,l]^n$, with an exterior PML of thickness $d$. In all tests, we set 
{
\begin{equation} 
    \alpha_j(x_j)=1+{\rm i}\tilde\sigma\max\{|x_j|-l,0\}, \quad j=1,\cdots,n.
\end{equation}
The error is measured in the relative \(H^1\)-norm over \(\Omega_h\), which is the union of the physical elements.
}
\subsection{Wave propagation without obstacles}

First, we simulate the Helmholtz problem \eqref{eq:model} without obstacles. All tests in two dimensions use $(l,d,\tilde\sigma)=(1,1,2)$, while those in three dimensions use $(0.5,0.2,8)$.
{Let $r=|x|$ and $s(r)=(r-0.15)/0.15$, the exact solution and source term are given by $u=\chi(r)\Phi(r)$ and $f=-\Delta u-k^2u$, respectively, where $\Phi(r) = H^1_0(kr)$ when $n=2$ and $\Phi(r)=e^{\mathrm{i}kr}/(4\pi r)$ when $n=3$, and}
\begin{equation}
    \chi(r)=0 \;\; (r\leq0.15),\qquad
    \chi(r)=\frac{e^{-1/s}}{e^{-1/s}+e^{-1/(1-s)}} \;\; (0.15<r<0.3),\qquad
    \chi(r)=1 \;\; (r\geq0.3).
\end{equation}

\begin{figure}[htbp]
    \centering
    \resizebox{\linewidth}{!}{%
        \includegraphics{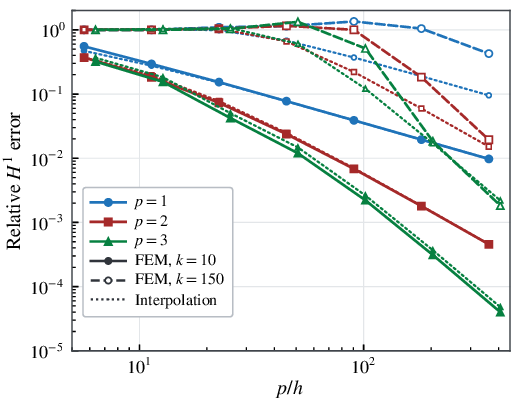}%
        \hspace{2pt}%
        \includegraphics[
            trim=18bp 0bp 0bp 0bp,
            clip
        ]{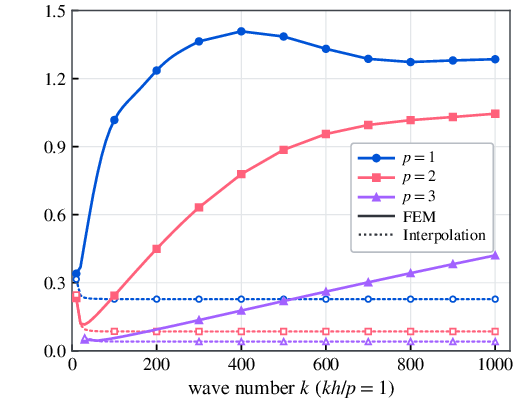}%
        \hspace{2pt}%
        \includegraphics[
            trim=18bp 0bp 0bp 0bp,
            clip
        ]{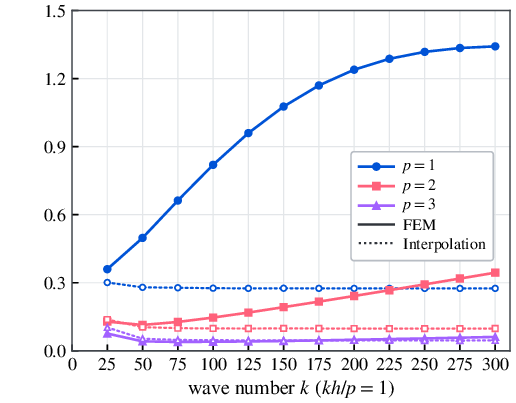}%
    }
    \vspace{-15pt}
    \caption{Left: fixed $k$ in 2D;\; Middle: fixed $kh/p=1$ in 2D;\; Right: fixed $kh/p=1$ in 3D.}
    \label{fig:numerical-results}
    \vspace{-3pt}
\end{figure}

Figure~\ref{fig:numerical-results} compares the relative $H^1$-errors of the finite element solutions and the corresponding interpolants for $p=1,2,3$. The left panel shows the results for fixed wavenumbers $k=10$ and $k=150$, and the middle and right panels show the results at fixed resolution $kh/p=1$ in two and three dimensions, respectively. 
It can be observed that, for $p=1$, the gap between the FEM and interpolation errors on coarse meshes indicates a pollution error, particularly at $k=150$. This gap is substantially smaller for $p=2,3$.
At fixed resolution $kh/p=1$, the interpolation errors remain nearly constant as $k$ increases, whereas the FEM errors generally increase. This behavior is observed in both two and three dimensions. Increasing $p$ indeed reduces the errors, although the pollution effect remains visible even for $p=3$ at large wavenumbers.

\subsection{Wave propagation with an obstacle}

\begin{figure}[htbp]
    \centering
    \resizebox{\linewidth}{!}{%
    \includegraphics{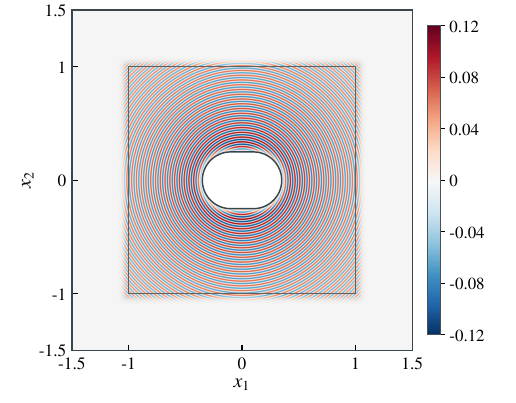}%
    \hspace{2pt}%
    \includegraphics{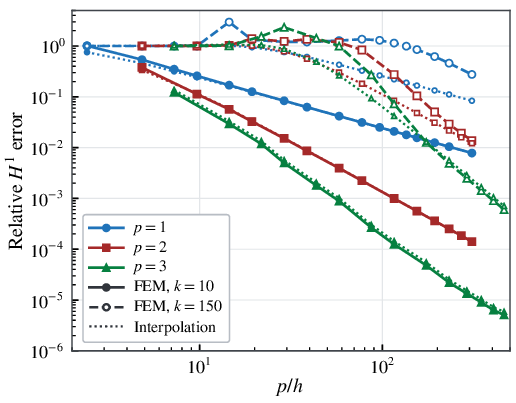}%
    \hspace{2pt}%
    \includegraphics{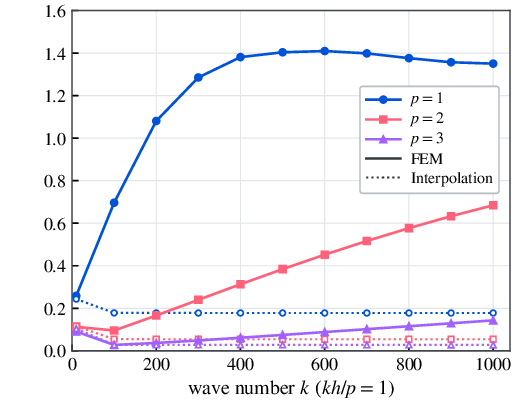}%
}
    \vspace{-15pt}
    \caption{Results for scattering by the stadium-shaped obstacle \(\Omega_0\). Left: $\Rea u_h$ for $k=150$; Middle: fixed $k$; Right: fixed $kh/p$.}
    \label{fig:circle-fixed-khp}
    \vspace{-3pt}
\end{figure}

Next, we consider the problem with a sound-soft obstacle. 
Let $(l,d,\tilde\sigma)=(1,0.5,6)$ and $\Omega_0=\{x\in\mathbb{R}^2:\varrho(x)<{0.25}\}$, where $\varrho(x)^2=(\max\{|x_1|-{0.1},0\})^2+x_2^2$.
The physical and computational domains are 
$\Omega_1=(-1,1)^2\setminus\overline{\Omega}_0$ and
$\Omega = ({-1.5},1.5)^2\setminus\overline{\Omega}_0$, respectively. The exact solution and source are given by $u=\chi H_0^{(1)}(kr)$ and $f=-\Delta u-k^2u$, where 
\begin{align*}
    \chi(x) = 
    \begin{cases}
        3s-3s^2+s^3, & 0 \leq s(x) < 1,\\
        1, & s(x) \geq 1,
    \end{cases}
    \quad\text{with}\quad
    s(x)=\frac{\varrho(x)^2-0.25^2}{0.35^2-0.25^2}.
\end{align*}
{By construction,  $u\in H^2(\Omega_1)$, but $\partial_{x_1}^2u$ has a nonzero jump across $x_1 = \pm 0.1$ for $0.25<|x_2|<0.35$. Hence $u \not\in H^3(\Omega_1)$.} Each of these jump segments is a union of mesh edges. The numerical results are shown in Figure \ref{fig:circle-fixed-khp}. 
As in the case without an obstacle, the pollution effect becomes the dominant source of inaccuracy as $k$ increases, while increasing the polynomial degree $p$ significantly reduces the pollution error.

\appendix

\section{Global extension of elliptic equations}\label{sec:extension}

Throughout this section, we consider a general 
second-order differential operator
\begin{align}
    \mcD = -a:D^2 + b \cdot \nabla + c, \label{eq:D-op}
\end{align}
where $a:D^2 = \sum_{r,s}a_{rs} \partial_{rs}$, and the derivatives are understood in the distributional sense. 

By the standard $H^2$-regularity theory for strongly elliptic operators (see, e.g., \cite[Theorem 4.16]{mclean00}), we have the following estimate.
\begin{proposition} \label{lem:H2-regularity}
    Assume that $a\in W^{1,\infty}(\mathbb{R}^n)$ is uniformly rotated elliptic and $b,c\in L^\infty(\mathbb{R}^n)$. 
    For any $v \in H^1(\mathbb{R}^n)$ such that $\mcD v \in L^2(\mathbb{R}^n)$ in the weak sense, we have $v\in H^2(\mathbb{R}^n)$ and
    \begin{align}\label{eq:D2stab}
        \|D^2 v\|_{L^2(\mathbb{R}^n)} \lesssim \|\mathcal{D} v\|_{L^2(\mathbb{R}^n)} + \|v\|_{L^2(\mathbb{R}^n)}. 
    \end{align}
\end{proposition}

We make the following assumption on the coefficients and the geometry.
\begin{assumption}\label{as:extension}
    The principal matrix $a=a^{\rm T} \in W^{1,\infty}(\Omega)$ is uniformly rotated elliptic, and $b,c \in L^{\infty}(\Omega)$. Moreover, 
    \begin{align}
        (I-\nu\nu^{\rm T})a\nu=0
        \quad\text{a.e. on }\partial\Omega,
        \label{cond:bdry}
    \end{align}
    where $\nu$ denotes the unit outward normal vector. 
\end{assumption}

\begin{proposition}[Extension of functions and equations] 
    \label{thm:extension}
    Under Assumption \ref{as:extension}, there exists a linear extension operator $E : L^2(\Omega) \to L_c^2(\mathbb{R}^n)$ such that 
    \begin{alignat}{2}
        &(Ev)|_\Omega = v, \quad \|Ev\|_{L^2(\mathbb{R}^n)} \lesssim \|v\|_{L^2(\Omega)}, &\quad &\forall v\in L^2(\Omega), \label{est:Ev-L2}\\
        &\|Ev\|_{H^j(\mathbb{R}^n)} \lesssim \|v\|_{H^j(\Omega)}, &\quad &\forall v\in H^j(\Omega) \cap H_0^1(\Omega),\;\; j=1,2. \label{est:Ev-Hj}
    \end{alignat}
    Moreover, there exist an extension $\tmcD$ of $\mcD$ and a bounded linear operator ${R}_{\mcD} : H_0^1(\Omega) \to L^2(\mathbb{R}^n)$ such that, for any $v\in H_0^1(\Omega)$ satisfying $\mcD v \in L^2(\Omega)$ in the distributional sense, 
    \begin{align}
        \tmcD (Ev) = E (\mcD v) + R_{\mcD}v, \qquad \|R_{\mcD}v\|_{L^2(\mathbb{R}^n)} \lesssim \|v\|_{H^1(\Omega)}.\label{eq:extension:D}
    \end{align}
\end{proposition}
\begin{proof}
    The proof consists of four steps. First, we construct a reflection map that maps points near the boundary into the domain. Second, we use these maps to define the reflected function and coefficients. Third, we derive the local reflected weak equation and establish $H^2$ regularity. Finally, we apply the cutoff and show that the resulting remainder $R_\mcD v$ involves only derivatives of $v$ of order at most one.

    {\bf Step 1. Reflection maps.} 
    As shown in Figure \ref{fig:domain-and-reflections}, we choose $\varepsilon>0$ small and let
    \[
    B_{L+\varepsilon}=\prod\nolimits_{r=1}^n(-L_r-\varepsilon,L_r+\varepsilon),\qquad
    K_\varepsilon=\{x\in\overline{\Omega}_0:
                    \operatorname{dist}(x,\Gamma_0)\ge\varepsilon\},
    \qquad
    \Omega_\varepsilon=B_{L+\varepsilon}\setminus K_\varepsilon.
    \]
    Then we define a reflection map $R$ that maps points in $\Omega_\varepsilon \setminus \overline\Omega$ to points inside $\Omega$ as follows. First, outside the box $B_L$, we define
    \begin{align*}
        R_r(t) = \begin{cases}
            -2L_r - t, & t < -L_r,\\
            t, & |t| \leq L_r,\\
            2L_r - t, & t > L_r,
        \end{cases}
    \end{align*}
    and let $R(x) = (R_1(x_1),\cdots,R_n(x_n))$. Therefore, $R|_{\Omega_\varepsilon \setminus \overline\Omega}$ is continuous and piecewise affine on the outer box sectors. For small $\varepsilon$, every such sector maps into $\Omega$. Set
    \begin{align*}
        I(x) = \{r : |x_r| > L_r\}, \qquad s(x) = (-1)^{|I(x)|}, \qquad J(x) = DR(x) = I - 2 \sum\nolimits_{r \in I(x)} e_r e_r^{\rm T}.
    \end{align*}
    An inverse $R^{-1}$ means the inverse of the chosen branch from the extension side to the original side, not a global inverse of the box folding.  

    Second, we define a reflection map $R$ from a thin one-sided tubular neighborhood of $\Gamma_0 = \partial\Omega_0$ inside the obstacle into $\Omega$. 
    Let $\nu(x)$ be the outward unit normal of the obstacle and prescribe the boundary data
    \begin{align*}
        R(p) = p, \qquad J(p) = DR(p) = I - 2\nu(p)\nu(p)^{\rm T}, \quad p \in \Gamma_0,
    \end{align*}
    which yields $R$ is a $C^{1,1}$ map {by Whitney extension theorem \cite[Chapter VI, Section 2, Theorem 4]{Stein1970}}.
    Since $DR$ is invertible on $\Gamma_0$ and $R|_{\Gamma_0}=\operatorname{id}$, the inverse function theorem and compactness give a $C^{1,1}$ inverse $R^{-1}$ for $R|_{\Omega_\varepsilon\cap\Omega_0}$ when $\varepsilon>0$ is sufficiently small. Moreover, $R(\Omega_\varepsilon\cap\Omega_0)\subset\Omega$, and both $J=DR$ and $J^{-1}$ are uniformly bounded.


    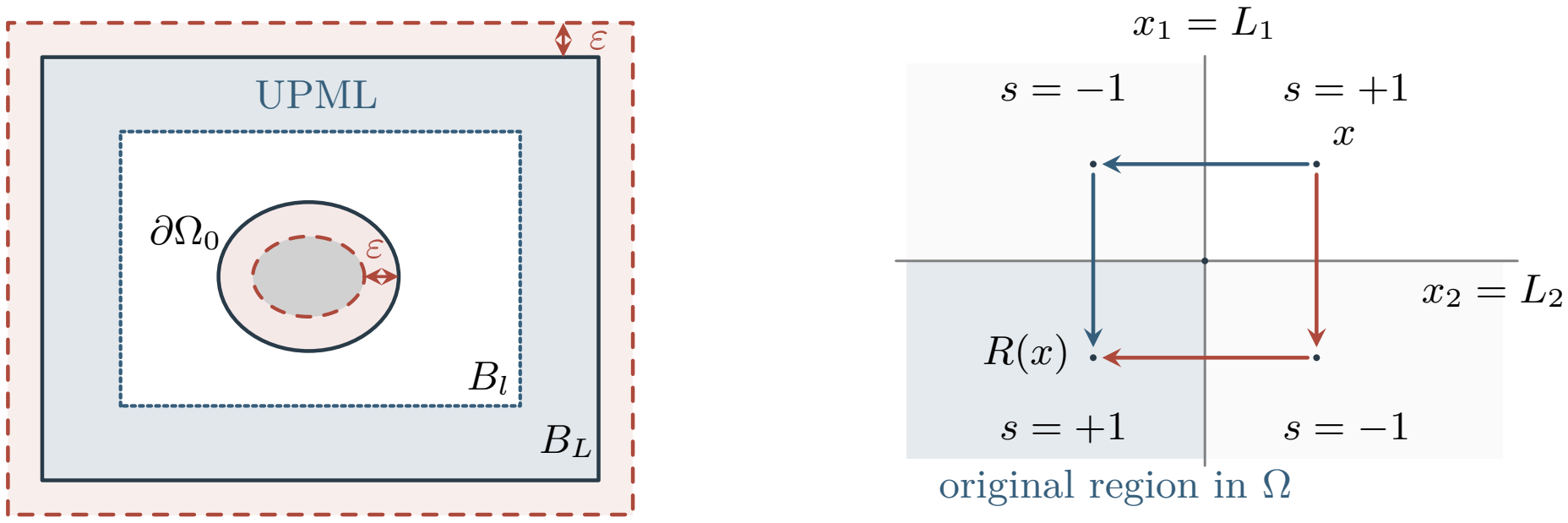
\begin{figure}[thbp]
        \centering
        \def\figscale{0.8} 
    
        \subfloat{%
            \begin{minipage}[c]{.45\textwidth}
                \centering
    
                \pgfmathsetlengthmacro{\unitLeft}{\figscale*\linewidth/9.5}
                \pgfmathsetmacro{\epsgap}{0.35/\figscale}
    
                \begin{tikzpicture}[
                    x=\unitLeft,y=\unitLeft,font=\small,
                    line cap=round,line join=round,>=stealth
                ]
                    \path[use as bounding box]
                        (0,0) rectangle (9.5,8);
    
                    \fill[upmlred!9]
                        ({1-\epsgap},{1.2-\epsgap})
                        rectangle
                        ({8.1+\epsgap},{6.6+\epsgap});
    
                    \fill[upmlblue!15]
                        (1,1.2) rectangle (8.1,6.6);
    
                    \fill[white]
                        (2,2.15) rectangle (7.1,5.65);
    
                    \draw[upmlred,dashed,line width=.85pt]
                        ({1-\epsgap},{1.2-\epsgap})
                        rectangle
                        ({8.1+\epsgap},{6.6+\epsgap});
    
                    \draw[upmlink,line width=.85pt]
                        (1,1.2) rectangle (8.1,6.6);
    
                    \draw[upmlblue,densely dotted,line width=.8pt]
                        (2,2.15) rectangle (7.1,5.65);
    
                    \fill[upmlred!12]
                        (4.4,3.8)
                        ellipse[x radius=1.15,y radius=.95];
    
                    \filldraw[
                        fill=black!18,
                        draw=upmlred,
                        dashed,
                        line width=.8pt
                    ]
                        plot[
                            domain=0:360,
                            samples=120,
                            smooth,
                            variable=\t
                        ]
                        (
                            {4.4+1.15*cos(\t)
                                -\epsgap*.95*cos(\t)/
                                sqrt(.95^2*cos(\t)^2+1.15^2*sin(\t)^2)},
                            {3.8+.95*sin(\t)
                                -\epsgap*1.15*sin(\t)/
                                sqrt(.95^2*cos(\t)^2+1.15^2*sin(\t)^2)}
                        ) -- cycle;
    
                    \draw[upmlink,line width=.85pt]
                        (4.4,3.8)
                        ellipse[x radius=1.15,y radius=.95];
    
                    \node[upmlblue] at (4.5,6.13) {UPML};
    
                    \node[above left] at (3.5,3.95)
                        {$\partial\Omega_0$};
    
                    \node at (6.7,2.5) {$B_l$};
                    \node at (7.7,1.7) {$B_L$};
    
                    \draw[upmlred,<->,line width=.7pt]
                        (7.65,6.6)--(7.65,{6.6+\epsgap});
    
                    \node[upmlred,right]
                        at (7.78,{6.6+\epsgap/2})
                        {$\varepsilon$};
    
                    \draw[upmlred,<->,line width=.7pt]
                        ({5.55-\epsgap},3.8)--(5.55,3.8);
    
                    \node[upmlred,above]
                        at ({5.47-\epsgap/2},3.84)
                        {$\varepsilon$};
    
                \end{tikzpicture}
            \end{minipage}%
        }
        \hspace{-0.6cm}
        \subfloat{%
            \begin{minipage}[c]{.45\textwidth}
                \centering
    
                \pgfmathsetlengthmacro{\unitRight}{\figscale*\linewidth/10}
    
                \begin{tikzpicture}[
                    x=\unitRight,y=\unitRight,font=\small,
                    line cap=round,line join=round,>=stealth
                ]
                    \path[use as bounding box]
                        (0,0) rectangle (10,6.6);
    
                    \fill[upmlblue!13]
                        (1,.65) rectangle (5,3.3);
    
                    \fill[black!2]
                        (1,3.3) rectangle (5,5.95);
    
                    \fill[black!2]
                        (5,.65) rectangle (9,3.3);
    
                    \draw[black!50,line width=.55pt]
                        (5,.55)--(5,6.05);
    
                    \draw[black!50,line width=.55pt]
                        (.85,3.3)--(9.2,3.3);
    
                    \node[above] at (5,6.07) {$x_1=L_1$};
                    \node[right] at (7.7,2.9) {$x_2=L_2$};
    
                    \node at (3.1,5.6) {$s=-1$};
                    \node at (6.9,5.6) {$s=+1$};
                    \node at (3.1,1.05) {$s=+1$};
                    \node at (6.9,1.05) {$s=-1$};
    
                    \draw[upmlblue,->,line width=.85pt]
                        (6.38,4.6)--(3.62,4.6);
    
                    \draw[upmlblue,->,line width=.85pt]
                        (3.5,4.46)--(3.5,2.14);
    
                    \draw[upmlred,->,line width=.85pt]
                        (6.5,4.46)--(6.5,2.14);
    
                    \draw[upmlred,->,line width=.85pt]
                        (6.38,2.0)--(3.62,2.0);
    
                    \foreach \p in {
                        (3.5,4.6),(6.5,4.6),
                        (3.5,2.0),(6.5,2.0),(5,3.3)
                    }
                        \fill[upmlink] \p circle[radius=.045];
    
                    \node[above right] at (6.5,4.65) {$x$};
                    \node[left] at (3.40,2.05) {$R(x)$};
    
                    \node[upmlblue,font=\small] at (3.8,.25)
                        {original region in $\Omega$};
    
                \end{tikzpicture}
            \end{minipage}%
        }
    
        \caption{
            Left: The enlarged UPML domain $\Omega_\varepsilon$.
            Right: Reflections near a corner.
        }
        \label{fig:domain-and-reflections}
    \end{figure}

    {\bf Step 2. Extensions of solutions and coefficients.} 
    For every $v\in L^2(\Omega)$, we define, almost everywhere on $\Omega_\varepsilon$, 
    \begin{align}
        E_0 v(x) = \begin{cases}
            v(x), & x\in\Omega,\\
            s(x)v(R(x)), & x\in\Omega_\varepsilon\setminus\overline B_L, \\
            -v(R(x)), & x\in\Omega_\varepsilon\cap\Omega_0.
        \end{cases}\label{eq:E0v}
    \end{align}
    Choose two cutoff functions $0 \leq \eta, \chi \leq 1$ in $C_c^\infty(\Omega_\varepsilon)$ with $\eta=1$ near $\overline\Omega$ and $\chi=1$ near $\supp \eta$, as shown in Figure \ref{fig:cutoff-margins}. 
    Then we define the full-space extension operator $E : L^2(\Omega) \to L_c^2(\mathbb{R}^n)$ by
    \begin{align}
        Ev(x) = \begin{cases}
            \eta(x)E_0v(x), & x\in\Omega_\varepsilon,\\
            0, & \text{outside }\Omega_\varepsilon.
        \end{cases}\label{eq:Ev}
    \end{align}
    The map $E$ depends only on the geometry, reflection maps and cutoff function $\eta$. It's obvious that $Ev|_\Omega = v$ and $\|Ev\|_{L^2(\mathbb{R}^n)} \lesssim \|v\|_{L^2(\Omega)}$, which gives \eqref{est:Ev-L2}. Moreover, for $v \in H_0^1(\Omega)$, the zero trace condition gives $Ev \in H^1(\mathbb{R}^n)$ and $\|Ev\|_{H^1(\mathbb{R}^n)} \lesssim \|v\|_{H^1(\Omega)}$, which is the case $j=1$ of \eqref{est:Ev-Hj}.

    \begin{figure}[thbp]
        \centering
        \resizebox{.6\textwidth}{!}{%
            \begin{tikzpicture}[
                x=1cm,
                y=0.8cm,
                font=\small,
                line cap=round,
                line join=round,
                >=stealth
            ]
                \path[use as bounding box]
                    (0,1.35) rectangle (10,4.6);

                \fill[upmlblue!8]
                    (1.1,1.25) rectangle (2.6,4.25);
                \draw[black!40,line width=.4pt]
                    (2.6,1.25)--(2.6,4.25);

                \draw[black!55,dashed,line width=.55pt]
                    (9,1.25)--(9,4.30);

                \draw[black!55,->,line width=.5pt]
                    (1.1,1.3)--(9.35,1.3);

                \draw[upmlblue,line width=.95pt]
                    (1.1,3.6)--(4.2,3.6)
                    .. controls (5.0,3.6) and (5.2,1.3)
                    .. (6.0,1.3)--(8.7,1.3);

                \draw[upmlred,dashed,line width=.8pt]
                    (1.1,3.6)--(6.6,3.6)
                    .. controls (7.25,3.6) and (7.35,1.3)
                    .. (8.0,1.3)--(8.7,1.3);

                \node[left] at (1.04,3.6) {$1$};
                \node[left] at (1.04,1.3) {$0$};

                \node[upmlblue,font=\small] at (1.85,2.35)
                    {$\Omega$};
                \node[upmlblue,font=\small] at (4.65,2.5)
                    {$\eta$};
                \node[upmlred,font=\small] at (7.85,2.55)
                    {$\chi$};

                \node at (9.5,4.10)
                    {$\partial\Omega_\varepsilon$};

                \node[upmlblue] at (3.65,4.0)
                    {$\eta=1$ near $\overline{\Omega}$};
                \node[upmlred] at (7.2,4.0)
                    {$\chi=1$ near $\operatorname{supp}\eta$};
            \end{tikzpicture}%
        }
        \caption{Schematic of the cutoff functions.}
        \label{fig:cutoff-margins}
    \end{figure}
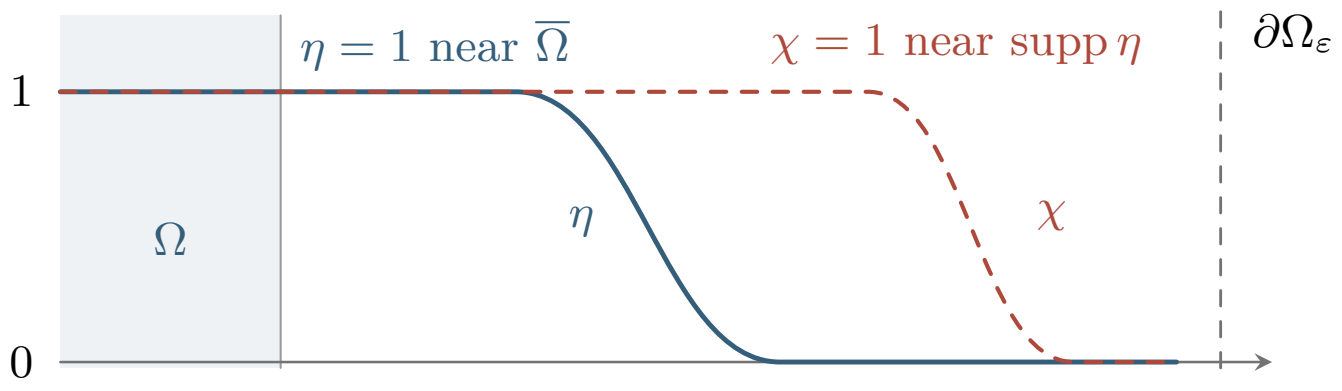
    
    With $J=DR$ on each reflected branch, we define the extended coefficients on $\Omega_\varepsilon$ by
    \begin{align}
        a_0(x) &= \begin{cases}
            a(x), & x\in\Omega,\\
            J^{-1}(a\circ R)J^{-\rm T}(x), & x\in\Omega_\varepsilon\setminus\overline\Omega,
        \end{cases}\label{eq:ae}
        \\
        b_0(x) &= \begin{cases}
            b(x), & x\in\Omega,\\
            J^{-1}(b\circ R + \sum\nolimits_{r,s}a_{0,rs} \partial_{rs}R)(x), & x\in\Omega_\varepsilon\setminus\overline\Omega,
        \end{cases}\label{eq:be}
        \\
        c_0(x) &= \begin{cases}
            c(x), & x\in\Omega,\\
            (c\circ R)(x), & x\in\Omega_\varepsilon\setminus\overline\Omega.
        \end{cases}\label{eq:ce}
    \end{align}
    In the outer part of $\Omega_\varepsilon$, $R$ is piecewise affine, so $J$ is diagonal with entries $\pm 1$ and $D^2R=0$ on each branch. Hence, $b_0=J(b\circ R)$. 
    In the inner domain $\Omega_0 \cap \Omega_\varepsilon$, however, $R \in C^{1,1}$ is generally nonlinear, and thus $D^2R$ need not vanish. 
    Denote by $\mcD_0 = -a_0:D^2 + b_0 \cdot \nabla + c_0$ the local extension of $\mcD$ in $\Omega_\varepsilon$. 
    The full-space extension $\tmcD$ of $\mcD$ is defined by
    \begin{align}
        \tmcD = -a^e:D^2 + b^e \cdot \nabla + c^e \quad \text{in }\Omega_\varepsilon, \qquad \tmcD = -\Delta \quad \text{outside }\Omega_\varepsilon,
    \end{align}
    where $a^e=\chi a_0 + (1-\chi)I$, $b^e=\chi b_0$, and $c^e=\chi c_0$. 
    Since $\chi=1$ in a neighborhood of $\supp\eta$, we have $\tmcD(Ev)=\mcD_0(Ev)$ there. Moreover, $\tmcD(Ev)=0$ outside $\supp\eta$.

    {\bf Step 3. Weak reflection and $H^2$ regularity.} 
    Let $V_-$ be a reflected patch and $V_+=R(V_-)$ its original counterpart.
    Let $V=V_+\cup\Gamma\cup V_-$, where $\Gamma \subset \partial\Omega$ is the common interface.
    Suppose $v\in H^1(V_+)$ has zero trace on $\Gamma$ and satisfies
    $\mcD v=f\in L^2(V_+)$ in the weak sense, with
    \[
        \mcD v=-\nabla\cdot(a\nabla v)+d\cdot\nabla v+cv,\;\;\text{where}\;\;
        d_s=b_s+\sum_r\partial_r a_{rs}.
    \]
    Write $v_0=v$ and $f_0=f$ on $V_+$ and $v_0=-v\circ R$ and
    $f_0=-f\circ R$ on $V_-$, which are the local odd extensions before the cutoff. 
    Set $j=1,\ d_0=d$ on $V_+$ and
    $j=|\det J|,\ d_0=J^{-1}(d\circ R)$ on $V_-$. The zero traces match at $\Gamma$, so $v_0 \in H^1(V)$ and $\|v_0\|_{H^1(V)}\lesssim\|v\|_{H^1(V_+)}$.
    For $\varphi\in C_c^\infty(V)$, the test function
    $\psi=\varphi|_{V_+}-(\varphi|_{V_-})\circ R^{-1} \in H_0^1(V_+)$. A change of  variables in the second term yields
    \begin{align*}
        \int_V j\bigl( a_0\nabla v_0\cdot\nabla\overline\varphi
            +(d_0\cdot\nabla v_0)\overline\varphi+c_0v_0\overline\varphi\bigr)
        &=\int_{V_+}
            \bigl( a\nabla v\cdot\nabla\overline\psi
                +(d\cdot\nabla v)\overline\psi+cv\overline\psi\bigr)\\
        &=\int_{V_+}f\overline\psi=\int_V jf_0\overline\varphi .
    \end{align*}
    Therefore, $v_0$ satisfies the following equation in the weak sense:
    \begin{align}
        -\nabla\cdot(ja_0\nabla v_0)+jd_0\cdot\nabla v_0+jc_0v_0
        =jf_0 \quad\text{in}\; V. \label{eq:Deve}
    \end{align}
    Noting $J=I-2\nu\nu^{\rm T}$ and $j=1$ on $\Gamma$, by the Assumption \ref{as:extension}, we have
    \begin{align*}
        a_0|_{\Gamma,-} = J^{-1} a J^{-\rm T}|_{\Gamma,+} = (I-2\nu\nu^{\rm T}) a (I-2\nu\nu^{\rm T})|_{\Gamma,+} = a|_{\Gamma,+}.
    \end{align*}
    Consequently, $a_0,\, j,\, ja_0\in W^{1,\infty}(V)$.
    On the reflected side, for $\zeta=J^{-{\rm T}}\xi$,
    \[
        \Rea(e^{\mi\theta}ja_0\xi\cdot\overline\xi)
        =j\Rea(e^{\mi\theta}(a\circ R)\zeta\cdot\overline\zeta)
        \ge jc_*|\zeta|^2\gtrsim|\xi|^2,
    \]
    where we have used the fact that $j$ is bounded away from zero and $J$ is bounded. 

    Applying the Piola identity
    $\sum_r\partial_r(jJ^{-1}_{ri})=0$ and
    $\partial_r J^{-1}=-J^{-1}(\partial_rJ)J^{-1}$ to $ja_0$, we get
    \[
        j^{-1}\nabla\cdot(ja_0)
        =J^{-1}\Bigl((\nabla\cdot a)\circ R
                    -\sum\nolimits_{r,s}a_{0,rs}\partial_{rs}R\Bigr).
    \]
    Hence, by \eqref{eq:be} and
    the definition of $d$, we have $jd_0-\nabla\cdot(ja_0)=jb_0$ on both sides. 
    Thus, \eqref{eq:Deve} implies $\mcD_0 v_0=f_0$ in the weak sense in $V$.

    The interior difference quotient estimate applied to \eqref{eq:Deve}
    gives, for $V'\Subset V$, $v_0 \in H^2(V')$ and
    \[
        \|v_0\|_{H^2(V')} \lesssim (1+\|c\|_\infty)\|v\|_{H^1(V_+)}+\|f\|_{L^2(V_+)}.
    \]
    At box corners apply the same weak reflection successively across the adjacent faces. Each step preserves the zero traces and the principal coefficient matching on the remaining faces.

    In addition, if $v\in H^2(\Omega) \cap H_0^1(\Omega)$, we have $-\Delta v \in L^2(\Omega)$. Then we cover $\supp \eta$ by finitely many such boundary patches and interior patches, where the branchwise $H^2$-bounds follow by change of
    variables and the Sobolev chain rule. 
    Noting $|Ev| \leq |E_0 v| = |v_0|$ on each patch, we have
    \[
        \|Ev\|_{H^2(\mathbb R^n)}
        \lesssim\|\Delta v\|_{L^2(\Omega)}+\|v\|_{H^1(\Omega)}
        \lesssim\|v\|_{H^2(\Omega)},
    \]
    which gives the case $j=2$ of \eqref{est:Ev-Hj}.

    {\bf Step 4. Estimates of the remainder.} 
    The reflected equation from Step 3 gives
    $\mcD_0(E_0v)=E_0(\mcD v)$ on $\Omega_\varepsilon$.
    Away from interfaces the same weak change of variables applies
    with tests supported in one branch. Since $\tmcD=\mcD_0$ near
    $\supp\eta$, the product rule gives
    \begin{align*}
        \tmcD(Ev) &= \tmcD(\eta E_0 v) = \mcD_0(\eta E_0 v) = \eta E_0(\mcD v) + [\mcD_0, \eta] (E_0 v).
    \end{align*}
    Therefore, the remainder operator is defined by
    \begin{align} \label{as:eq:change}
        R_{\mcD}v := [\mcD_0, \eta] (E_0 v) = -2(a_0\nabla\eta)\cdot\nabla(E_0v) + (-a_0:D^2\eta+b_0\cdot\nabla\eta )E_0v \quad\text{in }\Omega_\varepsilon,
    \end{align}
    and $R_{\mcD}v := 0$ outside $\Omega_\varepsilon$. The $L^2$ norm of $R_{\mcD}v$ is bounded by $C_{a,b,\eta}\|v\|_{H^1(\Omega)}$, where $C_{a,b,\eta}$ is independent of $c$. This completes the proof of Proposition \ref{thm:extension}.
\end{proof}
\begin{remark}\label{rmk:c-const}
    {\rm(i)} By \eqref{eq:E0v}--\eqref{eq:Ev} and \eqref{eq:ce}, for $c \in L^\infty(\Omega)$ with the extension $c^e = \chi c_0$, it holds
    \begin{align}
        E(cv) = \eta E_0(cv) = \chi c_0 Ev = c^e Ev \quad \forall v \in L^2(\Omega). \label{apn:eq:source}
    \end{align}
    {\rm(ii)} If $c$ is constant, we use $c$ in place of $c^e=\chi c_0$ as the zero-order coefficient of $\tmcD$ in $\mathbb{R}^n$, namely, 
    \[
        \mcD^e=-a^e:D^2+b^e\cdot\nabla+c.
    \]
\end{remark}

\par\medskip
\noindent\textbf{Declaration on AI use.}\enspace
ChatGPT (OpenAI) was used to improve the clarity of the English exposition. All mathematical statements, proofs, references, and computational results were independently checked by the authors, who take full responsibility for the content.
\bibliographystyle{siamplain}
\bibliography{upml_refs}

@book{af03,
  author       = {Adams, R. A. and Fournier, J. J. F.},
  title        = {Sobolev Spaces},
  edition      = {2nd},
  publisher    = {Academic Press},
  address      = {Amsterdam},
  year         = {2003}
}

@misc{ags26,
  author       = {Averseng, M. and Galkowski, J. and Spence, E. A.},
  title        = {{Cartesian} {PML} truncation for the {Helmholtz} equation is exponentially accurate at high frequency},
  howpublished = {arXiv preprint},
  year         = {2026},
  archivePrefix = {arXiv},
  eprint       = {2609.11343},
}

@article{berenger94,
  author       = {B{\'e}renger, J.-P.},
  title        = {A perfectly matched layer for the absorption of electromagnetic waves},
  journal      = {J. Comput. Phys.},
  year         = {1994},
  volume       = {114},
  number       = {2},
  pages        = {185--200}
}

@article{bp13,
  author       = {Bramble, J. H. and Pasciak, J. E.},
  title        = {Analysis of a {Cartesian} {PML} approximation to acoustic scattering problems in {$\mathbb{R}^2$} and {$\mathbb{R}^3$}},
  journal      = {J. Comput. Appl. Math.},
  year         = {2013},
  volume       = {247},
  pages        = {209--230}
}

@article{brenner20,
  author  = {Brenner, Susanne C.},
  title   = {A general superapproximation result},
  journal = {Comput. Methods Appl. Math.},
  year    = {2020},
  volume  = {20},
  number  = {4},
  pages   = {763--767},
  doi     = {10.1515/cmam-2020-0120}
}

@book{bs08,
  author       = {Brenner, S. C. and Scott, L. R.},
  title        = {The Mathematical Theory of Finite Element Methods},
  edition      = {3rd},
  publisher    = {Springer},
  address      = {New York},
  year         = {2008}
}

@article{cm08,
  author       = {Chandler-Wilde, S. N. and Monk, P.},
  title        = {Wave-number-explicit bounds in time-harmonic scattering},
  journal      = {SIAM J. Math. Anal.},
  year         = {2008},
  volume       = {39},
  number       = {5},
  pages        = {1428--1455}
}

@article{cgn+22,
  author       = {Chaumont-Frelet, T. and Gallistl, D. and Nicaise, S. and Tomezyk, J.},
  title        = {Wavenumber-explicit convergence analysis for finite element discretizations of time-harmonic wave propagation problems with perfectly matched layers},
  journal      = {Commun. Math. Sci.},
  year         = {2022},
  volume       = {20},
  number       = {1},
  pages        = {1--52},
  doi          = {10.4310/CMS.2022.v20.n1.a1}
}

@article{cl05,
  author       = {Chen, Z. and Liu, X.},
  title        = {An adaptive perfectly matched layer technique for time-harmonic scattering problems},
  journal      = {SIAM J. Numer. Anal.},
  year         = {2005},
  volume       = {43},
  number       = {2},
  pages        = {645--671}
}

@article{CW08,
  author       = {Chen, Z. and Wu, X. M.},
  title        = {An Adaptive Uniaxial Perfectly Matched Layer Method for Time-Harmonic Scattering Problems},
  journal      = {Numer. Math. Theory Methods Appl.},
  year         = {2008},
  volume       = {1},
  pages        = {113--137}
}

@article{cx13,
  author       = {Chen, Z. and Xiang, X.},
  title        = {A source transfer domain decomposition method for {Helmholtz} equations in unbounded domain},
  journal      = {SIAM J. Numer. Anal.},
  year         = {2013},
  volume       = {51},
  number       = {4},
  pages        = {2331--2356}
}

@article{cjm97,
  author       = {Chew, W. C. and Jin, J.-M. and Michielssen, E.},
  title        = {Complex coordinate stretching as a generalized absorbing boundary condition},
  journal      = {Microwave Opt. Technol. Lett.},
  year         = {1997},
  volume       = {15},
  pages        = {363--369}
}

@article{cf06,
  author       = {Cummings, P. and Feng, X.},
  title        = {Sharp regularity coefficient estimates for complex-valued acoustic and elastic {Helmholtz} equations},
  journal      = {Math. Models Methods Appl. Sci.},
  year         = {2006},
  volume       = {16},
  number       = {1},
  pages        = {139--160},
  doi          = {10.1142/S021820250600108X}
}

@article{dw15,
  author       = {Du, Y. and Wu, H.},
  title        = {Preasymptotic error analysis of higher order {FEM} and {CIP-FEM} for {Helmholtz} equation with high wave number},
  journal      = {SIAM J. Numer. Anal.},
  year         = {2015},
  volume       = {53},
  number       = {2},
  pages        = {782--804},
  doi          = {10.1137/140953125}
}

@article{DuWu2020,
  author       = {Du, Y. and Wu, H.},
  title        = {A pure source transfer domain decomposition method for {Helmholtz} equations in unbounded domain},
  journal      = {J. Sci. Comput.},
  year         = {2020},
  volume       = {83},
  eid          = {68}
}

@incollection{EsterhazyMelenk2012,
  author       = {Esterhazy, S. and Melenk, J. M.},
  title        = {On stability of discretizations of the {Helmholtz} equation},
  booktitle    = {Numerical Analysis of Multiscale Problems},
  series       = {Lecture Notes in Computational Science and Engineering},
  volume       = {83},
  publisher    = {Springer},
  address      = {Heidelberg},
  year         = {2012},
  pages        = {285--324},
  doi          = {10.1007/978-3-642-22061-6_9}
}

@article{fw09,
  author       = {Feng, X. and Wu, H.},
  title        = {Discontinuous {Galerkin} methods for the {Helmholtz} equation with large wave number},
  journal      = {SIAM J. Numer. Anal.},
  year         = {2009},
  volume       = {47},
  number       = {4},
  pages        = {2872--2896},
  doi          = {10.1137/080737538}
}

@article{gls23,
  author       = {Galkowski, J. and Lafontaine, D. and Spence, E. A.},
  title        = {Perfectly-matched-layer truncation is exponentially accurate at high frequency},
  journal      = {SIAM J. Math. Anal.},
  year         = {2023},
  volume       = {55},
  pages        = {3344--3394}
}

@article{glsw23,
  author       = {Galkowski, J. and Lafontaine, D. and Spence, E. A. and Wunsch, J.},
  title        = {Decompositions of high-frequency {Helmholtz} solutions via functional calculus, and application to the finite element method},
  journal      = {SIAM J. Math. Anal.},
  year         = {2023},
  volume       = {55},
  number       = {4},
  pages        = {3903--3958}
}

@article{gs25,
  author       = {Galkowski, J. and Spence, E. A.},
  title        = {Sharp preasymptotic error bounds for the {Helmholtz} {$h$}-{FEM}},
  journal      = {SIAM J. Numer. Anal.},
  year         = {2025},
  volume       = {63},
  number       = {1},
  pages        = {1--22},
  doi          = {10.1137/23M1546178}
}

@article{gs26a,
  author       = {Galkowski, J. and Spence, E. A.},
  title        = {Convergence theory for two-level hybrid {Schwarz} preconditioners for high-frequency {Helmholtz} problems},
  journal      = {SIAM J. Numer. Anal.},
  year         = {2026},
  volume       = {64},
  number       = {1},
  pages        = {29--54}
}

@article{gps19,
  author       = {Graham, I. G. and Pembery, O. R. and Spence, E. A.},
  title        = {The {Helmholtz} equation in heterogeneous media: A priori bounds, well-posedness, and resonances},
  journal      = {J. Differential Equations},
  year         = {2019},
  volume       = {266},
  number       = {6},
  pages        = {2869--2923}
}

@article{hetmaniuk07,
  author       = {Hetmaniuk, U.},
  title        = {Stability estimates for a class of {Helmholtz} problems},
  journal      = {Commun. Math. Sci.},
  year         = {2007},
  volume       = {5},
  number       = {3},
  pages        = {665--678},
  doi          = {10.4310/CMS.2007.v5.n3.a8}
}

@article{ho14,
  author  = {Hell, Tobias and Ostermann, Alexander},
  title   = {Compatibility conditions for {Dirichlet} and {Neumann}
             problems of {Poisson}'s equation on a rectangle},
  journal = {J. Math. Anal. Appl.},
  volume  = {420},
  number  = {2},
  pages   = {1005--1023},
  year    = {2014},
  doi     = {10.1016/j.jmaa.2014.06.034}
}

@article{ib95,
  author       = {Ihlenburg, F. and Babu{\v{s}}ka, I.},
  title        = {Finite element solution of the {Helmholtz} equation with high wave number. {Part I}. {T}he {$h$}-version of the {FEM}},
  journal      = {Comput. Math. Appl.},
  year         = {1995},
  volume       = {30},
  number       = {9},
  pages        = {9--37}
}

@article{ls98,
  author       = {Lassas, M. and Somersalo, E.},
  title        = {On the existence and convergence of the solution of {PML} equations},
  journal      = {Computing},
  year         = {1998},
  volume       = {60},
  number       = {3},
  pages        = {229--241}
}

@article{lly24,
  author       = {Li, B. and Li, Y. and Yang, Z.},
  title        = {An optimized {CIP-FEM} to reduce the pollution errors for the {Helmholtz} equation on a general unstructured mesh},
  journal      = {J. Comput. Phys.},
  year         = {2024},
  volume       = {511},
  eid          = {113120}
}

@article{lqxy24,
  author       = {Li, B. and Qiu, W. and Xie, Y. and Yu, W.},
  title        = {Weak discrete maximum principle of isoparametric finite element methods in curvilinear polyhedra},
  journal      = {Math. Comp.},
  year         = {2024},
  volume       = {93},
  number       = {345},
  pages        = {1--34}
}

@article{lw19,
  author       = {Li, Y. and Wu, H.},
  title        = {{FEM} and {CIP-FEM} for {Helmholtz} equation with high wave number and perfectly matched layer truncation},
  journal      = {SIAM J. Numer. Anal.},
  year         = {2019},
  volume       = {57},
  number       = {1},
  pages        = {96--126}
}

@article{lw25,
  author       = {Li, Y. and Wu, H.},
  title        = {Higher-order {FEM} and {CIP-FEM} for {Helmholtz} equation with high wave number and perfectly matched layer truncation},
  journal      = {J. Sci. Comput.},
  year         = {2025},
  volume       = {104},
  number       = {2},
  eid          = {47},
  pagetotal    = {25},
  doi          = {10.1007/s10915-025-02959-1}
}

@article{llw24,
  author       = {Lu, W. and Lai, J. and Wu, H.},
  title        = {On the well-posedness of {UPML} method for wave scattering in layered media},
  journal      = {CSIAM Trans. Appl. Math.},
  year         = {2024},
  volume       = {5},
  number       = {2},
  pages        = {264--294},
  doi          = {10.4208/csiam-am.SO-2023-0023}
}

@book{mclean00,
  author       = {McLean, W.},
  title        = {Strongly Elliptic Systems and Boundary Integral Equations},
  publisher    = {Cambridge University Press},
  year         = {2000}
}

@article{ms10,
  author       = {Melenk, J. M. and Sauter, S. A.},
  title        = {Convergence analysis for finite element discretizations of the {Helmholtz} equation with {Dirichlet}-to-{Neumann} boundary conditions},
  journal      = {Math. Comp.},
  year         = {2010},
  volume       = {79},
  number       = {272},
  pages        = {1871--1914}
}

@article{ms11,
  author       = {Melenk, J. M. and Sauter, S. A.},
  title        = {Wavenumber explicit convergence analysis for {Galerkin} discretizations of the {Helmholtz} equation},
  journal      = {SIAM J. Numer. Anal.},
  year         = {2011},
  volume       = {49},
  number       = {3},
  pages        = {1210--1243}
}

@article{ml68,
  author       = {Morawetz, C. S. and Ludwig, D.},
  title        = {An inequality for the reduced wave operator and the justification of geometrical optics},
  journal      = {Comm. Pure Appl. Math.},
  year         = {1968},
  volume       = {21},
  number       = {2},
  pages        = {187--203}
}

@article{firedrake,
  author       = {Rathgeber, F. and Ham, D. A. and Mitchell, L. and
                Lange, M. and Luporini, F. and McRae, A. T. T. and
                Bercea, G.-T. and Markall, G. R. and Kelly, P. H. J.},
  title        = {{Firedrake}: automating the finite element method by composing abstractions},
  journal      = {ACM Trans. Math. Software},
  year         = {2016},
  volume       = {43},
  number       = {3},
  eid          = {24},
  pagetotal    = {27}
}

@article{sw07,
  author       = {Shen, J. and Wang, L. L.},
  title        = {Analysis of a Spectral-{Galerkin} Approximation to the {Helmholtz} Equation in Exterior Domains},
  journal      = {SIAM J. Numer. Anal.},
  year         = {2007},
  volume       = {45},
  number       = {5},
  pages        = {1954--1978}
}

@book{Stein1970,
  author       = {Stein, E. M.},
  title        = {Singular Integrals and Differentiability Properties of Functions},
  series       = {Princeton Mathematical Series},
  volume       = {30},
  publisher    = {Princeton University Press},
  address      = {Princeton, NJ},
  year         = {1970}
}

@article{ty98,
  author       = {Turkel, E. and Yefet, A.},
  title        = {Absorbing {PML} boundary layers for wave-like equations},
  journal      = {Appl. Numer. Math.},
  year         = {1998},
  volume       = {27},
  number       = {4},
  pages        = {533--557}
}

@misc{wz26,
  author       = {Wang, Y. and Zheng, W.},
  title        = {Wavenumber-explicit stability and preasymptotic error analysis of {UPML} finite element method for obstacle scattering problems},
  howpublished = {arXiv preprint},
  year         = {2026},
  archivePrefix = {arXiv},
  eprint       = {2607.20331}
}

@article{zw13,
  author       = {Zhu, L. and Wu, H.},
  title        = {Preasymptotic error analysis of {CIP-FEM} and {FEM} for {Helmholtz} equation with high wave number. {Part~II}: {$hp$} version},
  journal      = {SIAM J. Numer. Anal.},
  year         = {2013},
  volume       = {51},
  number       = {3},
  pages        = {1828--1852},
  doi          = {10.1137/120874643}
}

@article{zw23,
    author  = {Zhou, Yu and Wu, Haijun},
    title   = {Dispersion Analysis of {CIP-FEM} for the {Helmholtz} Equation},
    journal = {SIAM J. Numer. Anal.},
    volume  = {61},
    number  = {3},
    pages   = {1278--1292},
    year    = {2023},
    doi     = {10.1137/21M143827X}
}

@incollection{hmp16,
    author    = {Hiptmair, Ralf and Moiola, Andrea and Perugia, Ilaria},
    title     = {A Survey of {Trefftz} Methods for the {Helmholtz} Equation},
    booktitle = {Building Bridges: Connections and Challenges in Modern Approaches to Numerical Partial Differential Equations},
    publisher = {Springer},
    year      = {2016},
    series  = {Lecture Notes in Computational Science and Engineering},
    volume  = {114},
    address = {Cham},
    pages   = {237--279},
}

@article{ghp09,
    author  = {Gittelson, Claude J. and Hiptmair, Ralf and Perugia, Ilaria},
    title   = {Plane Wave Discontinuous {Galerkin} Methods: Analysis of the {$h$}-Version},
    journal = {ESAIM Math. Model. Numer. Anal},
    volume  = {43},
    number  = {2},
    pages   = {297--331},
    year    = {2009}
}

@article{bs00,
    author  = {Babu{\v{s}}ka, Ivo M. and Sauter, Stefan A.},
    title   = {Is the Pollution Effect of the {FEM} Avoidable for the {Helmholtz} Equation Considering High Wave Numbers?},
    journal = {SIAM Rev.},
    volume  = {42},
    number  = {3},
    pages   = {451--484},
    year    = {2000}
}

@article{mps13,
    author  = {Melenk, Jens Markus and Parsania, A. and Sauter, Stefan A.},
    title   = {General {DG}-Methods for Highly Indefinite {Helmholtz} Problems},
    journal = {J. Sci. Comput.},
    volume  = {57},
    number  = {3},
    pages   = {536--581},
    year    = {2013}
}

@article{gp15,
    author  = {Gallistl, D. and Peterseim, D.},
    title   = {Stable Multiscale {Petrov}--{Galerkin} Finite Element Method for High Frequency Acoustic Scattering},
    journal = {Comput. Methods Appl. Mech. Engrg.},
    volume  = {295},
    pages   = {1--17},
    year    = {2015},
    doi     = {10.1016/j.cma.2015.06.017}
}

@article{peterseim16,
    author  = {Peterseim, Daniel},
    title   = {Eliminating the Pollution Effect in {Helmholtz} Problems by Local Subscale Correction},
    journal = {Math. Comp.},
    volume  = {86},
    number  = {305},
    pages   = {1005--1036},
    year    = {2017},
    doi     = {10.1090/mcom/3156}
}

@article{clx13,
    author  = {Chen, Huangxin and Lu, Peipei and Xu, Xuejun},
    title   = {A Hybridizable Discontinuous {Galerkin} Method for the {Helmholtz} Equation with High Wave Number},
    journal = {SIAM J. Numer. Anal.},
    volume  = {51},
    number  = {4},
    pages   = {2166--2188},
    year    = {2013},
    doi     = {10.1137/120883451}
}

@article{cz14,
    author  = {Cui, J. and Zhang, W.},
    title   = {An Analysis of {HDG} Methods for the {Helmholtz} Equation},
    journal = {IMA J. Numer. Anal.},
    volume  = {34},
    number  = {1},
    pages   = {279--295},
    year    = {2014},
    doi     = {10.1093/imanum/drt005}
}

@article{em77,
  author  = {Engquist, Bjorn and Majda, Andrew},
  title   = {Absorbing boundary conditions for the numerical simulation of waves},
  journal = {Mathematics of Computation},
  year    = {1977},
  volume  = {31},
  number  = {139},
  pages   = {629--651},
  doi     = {10.1090/S0025-5718-1977-0436612-4}
}

@article{bt80,
  author  = {Bayliss, Alvin and Turkel, Eli},
  title   = {Radiation boundary conditions for wave-like equations},
  journal = {Communications on Pure and Applied Mathematics},
  year    = {1980},
  volume  = {33},
  number  = {6},
  pages   = {707--725},
  doi     = {10.1002/cpa.3160330603}
}

@article{bgt82,
  author  = {Bayliss, Alvin and Gunzburger, Max and Turkel, Eli},
  title   = {Boundary conditions for the numerical solution of elliptic equations in exterior regions},
  journal = {SIAM Journal on Applied Mathematics},
  year    = {1982},
  volume  = {42},
  number  = {2},
  pages   = {430--451},
  doi     = {10.1137/0142032}
}

\end{document}